\documentclass[a4paper,12pt,reqno]{amsart}
\usepackage[T1]{fontenc}
\usepackage[utf8]{inputenc}
\usepackage{anyfontsize}
\usepackage[english]{babel}
\usepackage{stmaryrd}
\usepackage{amsthm,amsfonts,amsmath,amssymb}
\usepackage{verbatim}
\usepackage{siunitx}

\usepackage[%
	left=3cm,
	right=3cm,
	top=3.5cm,
	bottom=3.5cm,
	heightrounded,
	bindingoffset=0mm
]{geometry}

\usepackage{xfrac}
\usepackage{functan}
\usepackage{mathtools}
\usepackage{mathrsfs}

\numberwithin{equation}{section}
\allowdisplaybreaks

\usepackage[
colorlinks=true,
urlcolor=teal,
citecolor=magenta,
linkcolor=teal,
linktocpage,
pdfpagelabels,
bookmarksnumbered,
bookmarksopen,
breaklinks=true]
{hyperref}

\usepackage[capitalize,nameinlink,noabbrev]
{cleveref}

\usepackage[dvipsnames]{xcolor}
\usepackage{enumitem}

\theoremstyle{plain}
	\newtheorem{theorem}{Theorem}[section]
    \newtheorem{lemma}[theorem]{Lemma}
    \AddToHook{env/lemma/begin}{\crefalias{theorem}{lemma}}
    \crefname{lemma}{Lemma}{Lemmas}
	\newtheorem{proposition}[theorem]{Proposition}
    \AddToHook{env/proposition/begin}{\crefalias{theorem}{proposition}}
    \crefname{proposition}{Proposition}{Propositions}

    \AddToHook{env/corollary/begin}{\crefalias{theorem}{corollary}}
    \crefname{corollary}{Corollary}{Corollaries}
	\newtheorem{introthm}{Theorem}
    
    \crefname{introthm}{Theorem}{Theorems}

\theoremstyle{definition}
	\newtheorem{definition}[theorem]{Definition}
    \AddToHook{env/definition/begin}{\crefalias{theorem}{definition}}
    \crefname{definition}{Definition}{Definitions}

    \AddToHook{env/example/begin}{\crefalias{theorem}{example}}
    \crefname{example}{Example}{Examples}
	\newtheorem{remark}[theorem]{Remark}
    \AddToHook{env/remark/begin}{\crefalias{theorem}{remark}}
    \crefname{remark}{Remark}{Remarks}

\newcommand{\BK}{\mathcal{BK}}
\newcommand{\de}{\,\mathrm{d}}
\DeclareMathOperator{\diam}{diam}
\DeclareMathOperator{\dist}{dist}

\newcommand{\eqdef}{\vcentcolon=}
\newcommand{\Fp}{F_p}
\renewcommand{\H}{\mathcal{H}}

\DeclareMathOperator{\Per}{Per}

\newcommand{\R}{\mathbb{R}}
\newcommand{\wrel}{w^{(\mathrm{rel})}}
\DeclareMathOperator{\vspan}{span}

\title[Maximizing sequences for reverse Cheeger-type inequalities]
{A complete characterization\\
of maximizing sequences\\
for reverse Cheeger-type inequalities}

\author[G.~Saracco]{Giorgio Saracco}
\address[G.~Saracco]{Dipartimento di Matematica e Informatica, Universit\`a di Ferrara, via Machiavelli 30, 44121 Ferrara (FE), Italy}
\email{giorgio.saracco@unife.it}



\begin{document}

\begin{abstract}
Among \(N\)-dimensional convex bodies, the ratio \(\lambda_{1,p}^{1/p}/\lambda_{1,q}^{1/q}\) of the first eigenvalues of the Dirichlet \(p\)- and \(q\)-Laplacians, \(1\le q<p\le+\infty\), is known to be bounded from above by a constant which is sharp but never attained for \(N\ge 2\).
We characterize the maximizing sequences, in any dimension: a sequence of convex bodies is maximizing for one, equivalently for all, of these ratios if and only if, once normalized to unit minimal width, and up to rigid motions, the bodies converge locally in the Hausdorff sense to a slab.
Sufficiency holds with an explicit rate for every pair \((p,q)\), whereas necessity does so only for \(q=1\).
In this latter case, all the deficits are comparable to each other, asymptotically equal along maximizing sequences, and of the order of an explicit geometric asymmetry.
\end{abstract}

\maketitle

%%%%%%%%%%%%%%%%%%%%%%%%%
%%%%%%%%%%%%%%%%%%%%%%%%%
%%%%%%%%%%%%%%%%%%%%%%%%%
%%%%%%%%%%%%%%%%%%%%%%%%%

\section{Introduction}
\label{sec:intro}
Given an open, bounded set \(\Omega\subset\R^N\), its \emph{Cheeger constant} is defined as
\begin{equation}
\label{eq:defh}
h(\Omega)
\eqdef
\inf\left\{\,\frac{\Per(E)}{|E|}\ :\ E\subseteq\Omega,\ |E|>0\,\right\},
\end{equation}
where the infimum runs among sets of finite perimeter; for an introduction to the subject we refer to the surveys~\cite{Leo15,Par11}.
The constant owes its name to Cheeger, who in~\cite{Che70} used its Riemannian counterpart to provide a lower bound to the first eigenvalue of the Dirichlet Laplace--Beltrami operator.
In the Euclidean setting, denoting by
\[
\lambda_1(\Omega)
\eqdef
\inf\left\{\,\frac{\|\nabla u\|^2_2}{\|u\|_2^2}\ :\ u\in H^1_0(\Omega)\setminus\{0\}\,\right\}
\]
the first eigenvalue of the Dirichlet Laplacian on \(\Omega\), the celebrated \emph{Cheeger inequality} reads as
\begin{equation}
\label{eq:cheeger}
F_2[\Omega]
\eqdef
\frac{\lambda_1(\Omega)^{\frac12}}{h(\Omega)}
\ge
\frac12.
\end{equation}
No dimension-free constant larger than \(1/2\) can appear in~\eqref{eq:cheeger}, as balls of \(\R^N\) show in the limit \(N\to+\infty\), see~\cite[discussion following Rem.~3.4]{PS25}.
On the contrary, no upper bound holds, as \(F_2[\,\cdot\,]\) is unbounded from above among open sets, see~\cite[Thm.~2.9]{BBP23}.

Restricting the competitors to the class \(\BK^N\) of nonempty, bounded, open, and convex subsets of \(\R^N\), the lower bound is not affected, as \(1/2\) is still the optimal dimension-free constant, since balls are convex.
The upper bound, instead, changes drastically, as \(F_2[\,\cdot\,]\) becomes bounded from above.
Namely, for any \(N\ge 2\) one has the \emph{reverse Cheeger inequality}
\begin{equation}
\label{eq:reverse}
F_2[\Omega]
<
\frac{\pi}{2},
\qquad
\forall\,\Omega\in\BK^N,
\end{equation}
and the constant is sharp, as it is approached by the boxes \((0,1)\times(0,\ell)^{N-1}\) as \(\ell\to+\infty\), see~\cite[Prop.~4.1]{Par17} for \(N=2\) and~\cite[Cor.~4.1]{Bra20} for general \(N\).
This upper bound has a clear geometric interpretation: for any bounded interval \(I\subset\R\) one has
\[
\lambda_1(I)
=
\frac{\pi^2}{|I|^2}
\qquad
\text{and}
\qquad
h(I)
=
\frac{2}{|I|},
\]
so that
\begin{equation}
\label{eq:J1}
F_2[I]
=
\frac{\pi}{2}.
\end{equation}
In other words, the one-dimensional value of the Cheeger quotient bounds from above the \(N\)-dimensional ones, and it is never attained as soon as \(N\ge 2\).
Hence, the relevant question is a structural one: which sequences of convex bodies are maximizing?

In this paper, we answer this question in every dimension, and for a whole family of inequalities which contains~\eqref{eq:reverse}: a sequence of convex bodies is maximizing if and only if, at the scale of its minimal width, it looks like a slab on larger and larger regions, see \cref{thm:A}.
Moreover, we quantify this picture: the deficit of~\eqref{eq:reverse} is bounded from above and from below by powers of an explicit geometric quantity, with optimal exponents, see \cref{thm:B}, and it is comparable, up to constants, to an explicit index which measures how far the body is from containing a large portion of a slab, see \cref{thm:C}.

The reverse Cheeger inequality~\eqref{eq:reverse} was observed in the plane by Parini~\cite[Prop.~4.1]{Par17}, as a consequence of a classical inequality by P\'olya~\cite{Pol60}, and it was proved in any dimension, and for the \(p\)-Laplacian, by Brasco~\cite[Cor.~4.1]{Bra20}; see also~\cite[Prop.~3.10]{DPdBG20} for the anisotropic setting.
An extension beyond the convex class can be found in~\cite[Sect.~3]{CLS26}, while in the very recent preprint~\cite{DP26} it is recovered as a limit case of the monotonicity of \(p\mapsto\lambda_{1,p}^{1/p}/\pi_p\), which identifies the supremum of the ratios \(\lambda_{1,p}^{1/p}/\lambda_{1,q}^{1/q}\) among convex bodies, as conjectured by Parini~\cite{Par17}.

In the plane, the structural question was answered by Parini, who proved that a sequence of planar convex bodies with fixed minimal width is maximizing if and only if its diameter diverges~\cite[Prop.~4.1]{Par17}, see also~\cite[Prop.~3.11]{CLS26}.
This characterization was recently extended to a whole family of eigenvalue ratios in~\cite[Cor.~6.4]{DP26}.
In higher dimensions, however, the diameter alone is far too coarse, as it only controls one direction.
Indeed, for \(N\ge3\) the cylinders \(B^{N-1}_R\times(0,\ell)\) have fixed minimal width and diverging diameter, yet
\[
\lim_{\ell\to+\infty}F_2\big[B^{N-1}_R\times(0,\ell)\big]
<
\frac{\pi}{2},
\]
see~\cite[Ex.~3.12]{CLS26} and also~\cite[Rem.~6.5]{DP26}.
Comparing with boxes, this suggests that maximizing sequences should become thin in one direction compared to \emph{all} the orthogonal ones.

This is made precise in~\cite{CLS26}, where Cont, Leonardi, and the author introduced the \emph{principal widths}
\[
w^{(1)}(\Omega)
\le
w^{(2)}(\Omega)
\le
\dots
\le
w^{(N)}(\Omega)
\]
of a convex body \(\Omega\), recalled in \cref{def:pw} below.
Roughly speaking, \(w^{(1)}\) is the minimal width, and each \(w^{(i)}\) is obtained by minimizing the directional width among the directions orthogonal to a previously selected optimal frame.
In particular, the principal widths keep track of how many directions degenerate, and at which rates.
In terms of the \emph{relative width}
\begin{equation}
\label{eq:rel-width}
\wrel(\Omega)
\eqdef
\frac{w^{(1)}(\Omega)}{w^{(2)}(\Omega)}
\in(0,1],
\end{equation}
it was proved in~\cite[Thm.~5.1]{CLS26} that sequences of three-dimensional convex bodies with \(\wrel(\Omega_n)\to0\) are maximizing, and in~\cite[Thm.~5.6]{CLS26} that the same holds in any dimension within the restricted class of \emph{rhomboid-like} sets.
Moreover, it was conjectured that a vanishing relative width characterizes maximizing sequences among convex bodies, in any dimension.
In the plane, the conjecture holds, since for planar convex bodies with fixed minimal width a vanishing relative width amounts to a diverging diameter, see \cref{rem:planar}, so that it reduces to the result of Parini.

\subsection*{Main results}
The reverse Cheeger inequality~\eqref{eq:reverse} is one instance of a whole family of inequalities, which share the same structure.
For \(p\in(1,+\infty)\), let \(\lambda_{1,p}\) be the first eigenvalue of the Dirichlet \(p\)-Laplacian, so that \(\lambda_{1,2}=\lambda_1\), and let \(\pi_p^p\) be its value on the unit interval.
As \(p\to1\) one has \(\lambda_{1,p}(\Omega)\to h(\Omega)\), and as \(p\to+\infty\) one has \(\lambda_{1,p}(\Omega)^{1/p}\to1/\rho(\Omega)\), where \(\rho(\Omega)\) is the inradius of \(\Omega\), while \(\pi_p\to2\) in both cases, see~\cite{JLM99,KF03}.
Accordingly, following~\cite{BBP23,DP26}, we set \(\lambda_{1,1}\eqdef h\), \(\lambda_{1,\infty}^{1/\infty}\eqdef1/\rho\), and \(\pi_1=\pi_\infty\eqdef2\), and, for \(1\le q<p\le+\infty\), we consider the ratios
\[
F_{p,q}[\Omega]
\eqdef
\frac{\lambda_{1,p}(\Omega)^{1/p}}{\lambda_{1,q}(\Omega)^{1/q}},
\qquad
\text{with}
\qquad
\Fp
\eqdef
F_{p,1}
=
\frac{\lambda_{1,p}^{1/p}}{h},
\]
consistently with~\eqref{eq:cheeger}.
For every \(N\ge2\), one has
\begin{equation}
\label{eq:reverse-pq-intro}
F_{p,q}[\Omega]
<
\frac{\pi_p}{\pi_q},
\qquad
\forall\,\Omega\in\BK^N,
\end{equation}
where the constant \(\pi_p/\pi_q\) is the value of \(F_{p,q}[\,\cdot\,]\) on intervals, it is sharp, and it is never attained, see~\cite[Thm.~1.1 and Rem.~6.2]{DP26}, and~\cite[Cor.~4.1]{Bra20} for \(q=1\).
For \(q=1\) and \(p<\infty\), these are the reverse Cheeger inequalities for the \(p\)-Laplacian, while for \(q=1\) and \(p=\infty\) we get the purely geometric inequality \(\rho(\Omega)h(\Omega)>1\), see also~\cite[Lem.~B.1]{Bra20}, which says that \(1/\rho\) is a sharp lower bound for the Cheeger constant of convex bodies.
We measure the distance from optimality by the deficits
\[
\delta_{p,q}[\Omega]
\eqdef
1-\frac{\pi_q}{\pi_p}\,F_{p,q}[\Omega]
\in
(0,1).
\]
By the Hersch--Protter inequality~\eqref{eq:hersch-p} for \(\lambda_{1,p}\), and by the reverse Cheeger inequality~\eqref{eq:reverse-p} for \(\lambda_{1,q}\), all of them are controlled by the purely geometric one, namely \(\delta_{p,q}\le\delta_{\infty,1}=1-1/(\rho h)\), see~\eqref{eq:deficits}, so that a sequence along which \(\rho h\to1\) is maximizing for all the inequalities~\eqref{eq:reverse-pq-intro} at once.

Our main result is that all these inequalities have the same maximizing sequences, and that these are characterized by their local Hausdorff convergence to a slab, at the scale of their minimal width, or, equivalently, by the vanishing of a single and explicit geometric quantity, namely the relative width introduced above in~\eqref{eq:rel-width}.

\begin{introthm}
\label{thm:A}
Let \(N\ge2\), and let \((\Omega_n)_n\subset\BK^N\).
Then, the following are equivalent.
\begin{enumerate}[label=(\alph*)]
\itemsep0.2em
\item
\label{item:A-wrel}
\(\wrel(\Omega_n)\to0\).
\item
\label{item:A-some}
\(F_{p,q}[\Omega_n]\to\pi_p/\pi_q\) for some \(1\le q<p\le+\infty\).
\item
\label{item:A-every}
\(F_{p,q}[\Omega_n]\to\pi_p/\pi_q\) for every \(1\le q<p\le+\infty\).
\item
\label{item:A-slab}
Up to rigid motions, the rescaled bodies \(\Omega_n/w^{(1)}(\Omega_n)\) converge locally in the Hausdorff sense to the slab \((0,1)\times\R^{N-1}\).
\end{enumerate}
\end{introthm}

Choosing \((p,q)=(2,1)\), the equivalence between~\ref{item:A-wrel} and~\ref{item:A-some} positively answers the conjecture of~\cite{CLS26} in any dimension \(N\ge2\), while the equivalence between~\ref{item:A-some} and~\ref{item:A-every} answers the question raised in~\cite[Sect.~7]{DP26}, whether all the ratios \(F_{p,q}[\,\cdot\,]\) share the same maximizing sequences.
Condition~\ref{item:A-wrel} is the one which describes the geometry of maximizing sequences: they become thin in one direction compared to all the orthogonal ones.
Condition~\ref{item:A-slab} makes this precise: at the scale of their minimal width, maximizing sequences look like a slab on larger and larger regions, see \cref{prop:slab}; the choice of the rigid motions matters, see \cref{rem:slab-choice}.
On the contrary, conditions~\ref{item:A-some} and~\ref{item:A-every} are variational, and they are not easy to check directly, as neither the first eigenvalue nor the Cheeger constant is explicit in general.

In \cref{thm:A}, the implication from~\ref{item:A-wrel} to~\ref{item:A-every}, namely the sufficiency of a vanishing relative width, is quantitative for every pair \((p,q)\), while the converse implication, namely its necessity, is quantitative for \(q=1\), as the following statement shows.

\begin{introthm}
\label{thm:B}
Let \(N\ge2\) and let \(p\in(1,+\infty]\).
There exist constants \(c_N>0\) and \(g_{N,p}>0\) such that, for every \(\Omega\in\BK^N\), one has
\begin{equation}
\label{eq:B-upper}
\delta_{p,q}[\Omega]
\le
\delta_{\infty,1}[\Omega]
\le
c_N\sqrt{\wrel(\Omega)},
\qquad
\forall\,q\in[1,p),
\end{equation}
and
\begin{equation}
\label{eq:B-lower}
\delta_{p,1}[\Omega]
\ge
g_{N,p}\,\wrel(\Omega).
\end{equation}
Moreover, for \(q=1\), the exponents \(1/2\) and \(1\) in~\eqref{eq:B-upper} and~\eqref{eq:B-lower} are optimal, in every dimension.
\end{introthm}

The constants are explicit, see \cref{rem:c_N,rem:g_kp}.
It is worth noticing that, for \(q=1\), all the deficits are trapped between \(\wrel\) and \(\sqrt{\wrel}\), namely
\begin{equation}
\label{eq:chain-intro}
g_{N,p}\,\wrel(\Omega)
\le
\delta_{p,1}[\Omega]
\le
\delta_{\infty,1}[\Omega]
\le
c_N\sqrt{\wrel(\Omega)}.
\end{equation}
The first inequality in~\eqref{eq:B-upper} is elementary, see~\eqref{eq:deficits}, and it splits the proof of \cref{thm:B} into a purely geometric part, namely the upper bound \(\rho h\le1+c_N\sqrt{\wrel}\), see \cref{thm:sufficiency}, and a spectral one, namely the lower bound~\eqref{eq:B-lower}, see \cref{thm:qrc} for the spectral case \(p<\infty\), and \cref{prop:rho-h-lower} for the geometric case \(p=+\infty\).
In particular, the upper bound in~\eqref{eq:B-upper} extends to every dimension and to every convex body the sufficiency results of~\cite[Thms.~5.1 and~5.6]{CLS26}, which were proved for \((p,q)=(2,1)\), for \(N=3\) and for rhomboid-like bodies, respectively.
Owing to the chain~\eqref{eq:chain-intro}, the optimality of each exponent for \(q=1\) needs to be checked only at one of its ends: the exponent \(1/2\) by an explicit family of thin triangles, see \cref{prop:sharp}, and the exponent \(1\) by boxes, see \cref{rem:order}.
For \(q>1\), instead, the exponent \(1/2\) in~\eqref{eq:B-upper} is not optimal, see \cref{rem:ratios-improved}, and we do not know whether a lower bound as in~\eqref{eq:B-lower} holds, see \cref{rem:q-lower}.
Finally, no bound such as~\eqref{eq:B-lower} can hold in dimension one, as intervals attain the constant \(\pi_p/2\), see \cref{rem:k1}.

For \(q=1\), where both bounds in \cref{thm:B} are quantitative, more is true: all the deficits are comparable to each other and to an explicit geometric quantity.
Given \(\Omega\in\BK^N\) and \(t\in(0,1)\), we let
\begin{equation}
\label{eq:R-def}
R_\Omega(t)
\eqdef
\sup\Big\{\,R>0\,:\,g\big((0,1-t)\times B_R\big)\subseteq\frac{\Omega}{w^{(1)}(\Omega)}\,\Big\},
\end{equation}
where the supremum is taken also with respect to the rigid motions \(g\) of \(\R^N\), with \(R_\Omega(t)=0\) if the set is empty.
In words, \(R_\Omega(t)\) is the largest radius of a cylinder of height \(1-t\) over an \((N-1)\)-dimensional ball which, up to a rigid motion, is contained in \(\Omega\) rescaled to unit minimal width.
We call
\begin{equation}
\label{eq:eps-def}
\varepsilon(\Omega)
\eqdef
\inf\Big\{\,t\in(0,1)\,:\,R_\Omega(t)\ge\frac1t\,\Big\},
\end{equation}
with \(\varepsilon(\Omega)=1\) if the set is empty, the \emph{cylinder defect} of \(\Omega\): roughly speaking, it is the smallest \(\varepsilon\) such that \(\Omega\), at unit minimal width, contains a cylinder of height \(1-\varepsilon\) over a ball of radius \(1/\varepsilon\).
This is an asymmetry index, which measures how far \(\Omega\) is from the slab, the asymptotically optimal shape.

\begin{introthm}
\label{thm:C}
Let \(N\ge2\) and \(p\in(1,+\infty)\).
There exist constants \(C_{N,p}>0\) and \(K_N\ge\kappa_N>0\) such that, for every \(\Omega\in\BK^N\), one has
\begin{equation}
\label{eq:reverse-intro}
\delta_{p,1}[\Omega]
\le
\delta_{\infty,1}[\Omega]
\le
C_{N,p}\,\delta_{p,1}[\Omega]
\end{equation}
and
\begin{equation}
\label{eq:eps-intro}
\kappa_N\,\varepsilon(\Omega)
\le
\delta_{\infty,1}[\Omega]
\le
K_N\,\varepsilon(\Omega).
\end{equation}
Moreover, if \((\Omega_n)_n\subset\BK^N\) satisfies \(\wrel(\Omega_n)\to0\), then \(\delta_{p,1}[\Omega_n]/\delta_{\infty,1}[\Omega_n]\to1\).
\end{introthm}

Hence, the deficits of all the reverse Cheeger inequalities \(\Fp<\pi_p/2\), for all \(p\), are comparable to each other and to the cylinder defect, up to constants depending only on \(N\) and \(p\), and they coincide to first order along maximizing sequences.
The constants \(\kappa_N\) and \(K_N\) are explicit, see \cref{rem:kappa_N}.
The relative width and the cylinder defect are related by
\begin{equation}
\label{eq:eps-wrel-intro}
\frac{\wrel(\Omega)}{2}
\le
\varepsilon(\Omega)
\le
2\sqrt{(N-1)\,\wrel(\Omega)},
\end{equation}
see \cref{prop:slab}.
Thus, the relative width decides whether a sequence is maximizing, whereas, for \(q=1\), the cylinder defect gives the exact order of the deficits.
By~\eqref{eq:eps-intro} and \cref{prop:sharp,rem:order}, both bounds in~\eqref{eq:eps-wrel-intro} are attained in order, by boxes and by thin right triangles respectively, and this explains the window between \(\wrel\) and \(\sqrt{\wrel}\) in~\eqref{eq:chain-intro}.

Since the supremum in~\eqref{eq:reverse-pq-intro} is not attained, the relative width and the cylinder defect do not measure the distance from an optimizer, but rather from the asymptotic, one-dimensional behavior of maximizing sequences, in the spirit of sharp quantitative inequalities with degenerate extremals, such as the quantitative nonlinear Poincar\'e inequality of~\cite{ABF26}, whose almost optimal domains are close to thin cylinders.
In this respect, \cref{thm:C} identifies the exact order of the deficits for \(q=1\), as the two bounds in~\eqref{eq:eps-intro} have the same order, whereas, for instance, the two-sided bounds on the deficit of P\'olya's functional in~\cite[Thm.~1.3]{AGS26} have different exponents.

The key ingredient in the proof of \cref{thm:C}, which may be of independent interest, is an upper bound on \(\lambda_{1,p}\) which reverses the Hersch--Protter inequality~\eqref{eq:hersch-p} up to higher order terms, see \cref{prop:reverse-HP}.
In terms of the deficits, it reads as
\begin{equation}
\label{eq:HP-intro}
\delta_{\infty,p}[\Omega]
\le
C_{N,p}'\,\delta_{\infty,1}[\Omega]^{\eta_p},
\qquad
\text{where }
\eta_p
=
\frac{2\min\{p,2\}}{\min\{p,2\}+1}
>
1,
\end{equation}
for every \(p\in(1,+\infty)\) and \(\Omega\in\BK^N\), with \(C_{N,p}'>0\) depending only on \(N\) and \(p\).
In words, the deficit of the Hersch--Protter inequality is of higher order than the geometric one.
Since \(1-\delta_{\infty,1}=(1-\delta_{\infty,p})(1-\delta_{p,1})\), see~\eqref{eq:deficits-product}, this means that \(\delta_{p,1}\) and \(\delta_{\infty,1}\) coincide to first order.
Together with the comparability of \(\delta_{\infty,1}[\Omega]\) with \(\varepsilon(\Omega)\), see \cref{prop:cylinder-defect}, this gives \cref{thm:C}.

\subsection*{Strategy of the proofs}
The sufficiency, in the geometric form \(\rho h\le1+c_N\sqrt{\wrel}\), is proved by testing the Cheeger constant with an inscribed cylinder, of height close to the minimal width, over an \((N-1)\)-dimensional ball whose radius is bounded from below in terms of the second principal width, see \cref{lem:cyl-competitor}.
Such a cylinder is found by looking at the fibers of \(\Omega\) along a first principal direction, which are nearly full over a large ball of the projection of \(\Omega\) onto the orthogonal hyperplane, see \cref{lem:full-fibers,prop:slab}.
This is where we depart from~\cite{CLS26}, where the competitor is an inscribed parallelepiped, which confines~\cite[Thm.~5.1]{CLS26} to \(N=3\) and calls for the rhomboid-like assumption in~\cite[Thm.~5.6]{CLS26}.

The necessity for \(q=1\) rests on a quantitative decay of the perimeter of the inner parallel sets of the Cheeger set of \(\Omega\): at distance \(t\) from its boundary, they lose a fraction of perimeter of order \(t/w^{(2)}(\Omega)\), see \cref{lem:decay}.
This follows from the Steiner formula and from a comparison between the first two quermassintegrals in terms of the second principal width, see \cref{lem:W1W2}.
The decay directly gives the lower bound on \(\rho h-1\), see \cref{prop:rho-h-lower}, and, plugged into P\'olya's argument, which tests the eigenvalue with a function of the distance from the boundary of the Cheeger set, it gives the lower bound on \(\delta_{p,1}\), see \cref{thm:qrc}.
For \(q>1\), P\'olya's argument is not available, and we argue by compactness, slicing convex bodies along their principal directions, see \cref{thm:ratios}.

The comparability of the deficits rests on the reverse Hersch--Protter inequality~\eqref{eq:HP-intro}.
When \(\rho h-1\) is small, the Cheeger set of \(\Omega\), at unit minimal width, contains a cylinder of height \(1-O(\rho h-1)\) over a ball of radius of order \((\rho h-1)^{-1}\), see~\eqref{eq:cylinder}.
By convexity, interpolating between this cylinder and a diameter of an inball of \(\Omega\) gives a cylinder in \(\Omega\) of height close to \(2\rho(\Omega)\) and of large radius, whose first eigenvalue we estimate as for products, see \cref{lem:products}, and an optimal choice of the interpolation parameter gives the exponent \(\eta_p>1\), see \cref{prop:reverse-HP}.
The same cylinder, together with \cref{lem:cyl-competitor}, shows that \(\rho h-1\) is comparable to the cylinder defect, see \cref{prop:cylinder-defect}, while, for large values of the deficits, the comparability follows from \cref{thm:B}.

\subsection*{Related results}
The minimization of \(F_{p,q}[\,\cdot\,]\) on \(\BK^N\) has also been studied: the infimum is nonincreasing in \(N\), see~\cite{BBP23}, and, for \(q=1\), it is attained and strictly decreasing in \(N\), although the minimizers are not known, see~\cite{PS25}, while the existence of minimizers in the general case is still open, see~\cite{BBP23}.
The supremum \(\pi_p/\pi_q\), instead, does not depend on \(N\) and is never attained, and \cref{thm:A,thm:B} explain why: the only way to approach it is to collapse to a one-dimensional profile.

Thinning convex sets also play a central role in the quantitative study of P\'olya-type functionals.
For the functional involving torsional rigidity and first eigenvalue, a bound under a thinning condition was proved in~\cite[Thm.~1.5 \& Cor.~1.6]{BFNT16}, see also~\cite{BFNT20}, and, by \cref{lem:rho-w,lem:proj} and the Hersch--Protter inequality, their condition is equivalent to a vanishing relative width.
For P\'olya's functional, a quantitative bound in terms of the ratio between minimal width and diameter was recently proved in~\cite[Prop.~1.5]{AGS26}, by the same scheme we follow in \cref{sec:qrc}, namely testing the eigenvalue with a function of the distance from the boundary.
Its maximizing sequences are different, though: in \(\R^3\), the right pyramids of fixed height over larger and larger squares have vanishing relative width, hence they are maximizing for every \(\Fp[\,\cdot\,]\) by \cref{thm:A}, but not for P\'olya's functional, as they are circumscribed to a ball, see~\cite[Thm.~1.3]{AGS26}.
Quantitative information on optimizing sequences has also been obtained for the Makai functional in higher dimensions~\cite{AGS26b}, and sharp Makai-type inequalities for Poincar\'e--Sobolev constants have been proved in~\cite{PP26}.
Finally, in the plane, the sharp upper bound on the Cheeger constant of~\cite{Fto21}, see also~\cite{FMP24}, gives the last inequality in~\eqref{eq:chain-intro} with the sharp constant, see \cref{rem:planar-sharp}.

\subsection*{Organization of the paper}
In \cref{sec:prelim}, we fix the notation and collect some preliminary results, while \cref{sec:suff,sec:qrc,sec:reverse-estimate} are devoted to the sufficiency, to the necessity, and to the comparability of the deficits, respectively.
In \cref{sec:cons}, we prove \cref{thm:A,thm:B,thm:C}.

\subsection*{Acknowledgments}
The author is a member of INdAM--GNAMPA.

\subsection*{Data availability statement}
This manuscript has no associated data.

%%%%%%%%%%%%%%%%%%%%%%%%%
%%%%%%%%%%%%%%%%%%%%%%%%%
%%%%%%%%%%%%%%%%%%%%%%%%%
%%%%%%%%%%%%%%%%%%%%%%%%%

\section{Notation and preliminary results}
\label{sec:prelim}
In this section, we fix the notation, we recall some classical facts, and we prove some auxiliary results on convex bodies and on the first eigenvalue of the \(p\)-Laplacian.

\subsection{Notation}
Throughout the paper, for \(N\ge1\) we denote by \(\BK^N\) the class of nonempty, bounded, open, and convex subsets of \(\R^N\), whose elements we call \emph{convex bodies}.
We remark that in~\cite{CLS26} convex bodies are taken closed.
This plays no role, since all the quantities we consider are unaffected by this choice, see~\cite[Sect.~2]{CLS26}.

For an open, bounded set \(\Omega\subset\R^N\), the quantities \(h(\Omega)\), \(\lambda_1(\Omega)\), and \(F_2[\Omega]\) are defined as in the Introduction.
When evaluated on a convex body of \(\R^k\), the first eigenvalue, the Cheeger constant, the perimeter, and the volume are the \(k\)-dimensional ones, and, when the ambient dimension needs to be displayed, we write \(h_k\) for the Cheeger constant computed in \(\R^k\).
We denote by \(|\cdot|\) the Lebesgue measure, by \(\H^m\) the \(m\)-dimensional Hausdorff measure, by \(B_r(z)\) the open ball of radius \(r\) centered at \(z\), with \(B_r=B_r(0)\), by \(\rho(\Omega)\) the inradius of \(\Omega\), and by \(\diam(\Omega)\) its diameter.
We recall that balls are self-Cheeger, so that for balls in \(\R^k\) one has
\begin{equation}
\label{eq:balls}
h(B_r)
=
\frac kr.
\end{equation}

We shall use without further mention the following well-known elementary properties.
On the one hand, for any \(t>0\) one has
\[
h(t\Omega)
=
\frac{h(\Omega)}{t}
\qquad
\text{and}
\qquad
\lambda_1(t\Omega)
=
\frac{\lambda_1(\Omega)}{t^2}.
\]
On the other hand, if \(\Sigma\subseteq\Omega\), then
\[
h(\Sigma)\ge h(\Omega)
\qquad
\text{and}
\qquad
\lambda_1(\Sigma)\ge\lambda_1(\Omega).
\]
In particular, \(F_2[\,\cdot\,]\) is invariant under rigid motions and dilations.

Given a convex set \(\Omega\) and a unit vector \(u\), we denote by
\[
\sigma_\Omega(u)
=
\sup_{x\in\Omega}\langle x,u\rangle
\qquad
\text{and}
\qquad
w_u(\Omega)
=
\sigma_\Omega(u)+\sigma_\Omega(-u)
\]
its support function and its width in the direction \(u\), respectively.
Clearly,
\[
w_u(\Omega)=w_u(\overline{\Omega})\le\diam(\Omega),
\]
and directional widths are increasing with respect to set inclusion.
Extended to every vector of \(\R^N\) by the same formula, the support function is positively homogeneous of degree one.
If \(\Omega=A\times B\), with \(A\subset\R^a\) and \(B\subset\R^b\), and \(u=(u',u'')\in\R^a\times\R^b\), then, since the supremum of a sum of functions of independent variables is the sum of the suprema, we have \(\sigma_{A\times B}(u)=\sigma_A(u')+\sigma_B(u'')\), so that
\begin{equation}
\label{eq:product-widths}
w_u(A\times B)
=
|u'|\,w_{u'/|u'|}(A)+|u''|\,w_{u''/|u''|}(B),
\end{equation}
with the convention that a term vanishes when the corresponding component of \(u\) does.
Finally, the \emph{minimal width} of \(\Omega\) is
\[
w^{(1)}(\Omega)
=
\min_{u\in\mathbb{S}^{N-1}}w_u(\Omega).
\]
We refer the interested reader to~\cite[Chap.~1]{Sch14book} for these notions.

\subsection{Inradius, minimal width, and Cheeger constant}
We recall some classical inequalities that relate the inradius \(\rho(K)\) of a convex body \(K\) to its minimal width \(w^{(1)}(K)\), to its Cheeger constant \(h(K)\), and to its first Dirichlet eigenvalue \(\lambda_1(K)\).

\begin{lemma}[Inradius and minimal width]
\label{lem:rho-w}
For every \(K\in\BK^k\) one has
\begin{equation}
\label{eq:rho-w}
2\rho(K)\le w^{(1)}(K)\le 2k\,\rho(K).
\end{equation}
\end{lemma}

The first inequality in~\eqref{eq:rho-w} is trivial, since directional widths are increasing with respect to set inclusion, and every ball of radius \(\rho\) has width \(2\rho\) in any direction.
The second one is a (non-sharp) consequence of Steinhagen's Theorem~\cite{Ste22}, see also~\cite{BH93}.

We shall also need an elementary fact on the widths of large convex subsets of convex bodies.

\begin{lemma}
\label{lem:large-subsets}
Let \(k\ge1\), and let \(P,Q\in\BK^k\) with \(Q\subseteq P\) and \(|Q|\ge|P|/2\).
Then, \(w_u(Q)\ge w_u(P)/(2k)\) for every \(u\in\mathbb{S}^{k-1}\).
In particular, \(w^{(1)}(Q)\ge w^{(1)}(P)/(2k)\).
\end{lemma}

\begin{proof}
Fix \(u\in\mathbb{S}^{k-1}\), and let \(f(t)\eqdef\H^{k-1}\big(P\cap\{\langle y,u\rangle=t\}\big)\) for \(t\in\R\).
Let \(a^-,a^+\in\overline P\) be such that \(\langle a^\pm,u\rangle=\pm\sigma_P(\pm u)\), and let \(t\in\big(-\sigma_P(-u),\sigma_P(u)\big)\).
By convexity, \(\overline P\) contains the two cones with base \(P\cap\{\langle y,u\rangle=t\}\) and vertices \(a^-\) and \(a^+\), which lie on opposite sides of the hyperplane \(\{\langle y,u\rangle=t\}\), and whose heights add up to \(w_u(P)\).
Hence, \(|P|\ge f(t)\,w_u(P)/k\) for all \(t\), the inequality being trivial for \(t\notin \big(-\sigma_P(-u),\sigma_P(u)\big)\).
Since \(Q\) lies in a slab of width \(w_u(Q)\) orthogonal to \(u\), by the assumption \(|Q|\ge|P|/2\), by Fubini's Theorem, by the inclusion \(Q\subseteq P\), and by the above inequality, we get
\begin{align*}
\frac{|P|}{2}
\le
|Q|
=
\int_{-\sigma_Q(-u)}^{\sigma_Q(u)}\H^{k-1}\big(Q\cap\{\langle y,u\rangle=t\}\big)\de t
&
\le
w_u(Q)\,\sup_{t\in\R}f(t)
\\
&
\le
w_u(Q)\,\frac{k\,|P|}{w_u(P)},
\end{align*}
which, up to rearranging, is the claim.
\end{proof}

\begin{lemma}[Cheeger constant, first eigenvalue, and inradius]
\label{lem:slab}
For every \(K\in\BK^k\) one has
\begin{equation}
\label{eq:h-rho}
\frac{1}{\rho(K)}
\le
h(K)
\le
\frac{k}{\rho(K)}
\qquad
\text{and}
\qquad
\lambda_1(K)
\ge
\frac{\pi^2}{4\rho(K)^2}.
\end{equation}
In particular,
\begin{equation}
\label{eq:slab}
h(K)\, w^{(1)}(K)
\ge
2
\qquad
\text{and}
\qquad
\lambda_1(K)\,\big(w^{(1)}(K)\big)^2
\ge
\pi^2.
\end{equation}
\end{lemma}

The lower bound in the first inequality follows by using that a convex set has a unique Cheeger set which is convex itself~\cite{AC09} combined with~\cite[Lem.~B.1]{Bra20}; see also~\cite[Rem.~6.2]{DP26}.
The upper bound comes from the monotonicity with respect to inclusion and~\eqref{eq:balls}.
The lower bound on \(\lambda_1(K)\) is the Hersch--Protter inequality, proved in~\cite{Her60} for \(k=2\) and in~\cite{Pro81} for any \(k\).
Finally,~\eqref{eq:slab} follows from~\eqref{eq:h-rho} and the first inequality in~\eqref{eq:rho-w}.

\subsection{The principal widths}
We now recall the definition of principal widths, introduced in~\cite{CLS26}, and some of their properties.

\begin{definition}[{\cite[Def.~4.1]{CLS26}}]
\label{def:pw}
Let \(\Omega\in\BK^N\).
We set \(w^{(1)}(\Omega)\) to be the minimal width of \(\Omega\), and
\[
V^{(1)}(\Omega)
=
\{\,\nu^{(1)}\in\mathbb{S}^{N-1}\,:\,w_{\nu^{(1)}}(\Omega)=w^{(1)}(\Omega)\,\}.
\]
Recursively, for \(i=2,\dots,N\), we set
\[
w^{(i)}(\Omega)
=
\inf\Big\{\,w_{u}(\Omega)\,:\,u\in\mathbb{S}^{N-1},\ u\perp\nu^{(j)},\, \forall j<i,\,\ (\nu^{(j)})_{j=1}^{i-1}\in V^{(i-1)}(\Omega)\,\Big\},
\]
and
\[
V^{(i)}(\Omega)
=
\big\{\,(\nu^{(j)})_{j=1}^i\in V^{(i-1)}(\Omega)\times\mathbb{S}^{N-1}\,:\,\nu^{(i)}\perp\nu^{(j)},\, \forall j<i,\ w_{\nu^{(i)}}(\Omega)=w^{(i)}(\Omega)\,\big\}.
\]
Each value \(w^{(i)}(\Omega)\) is called the \emph{\(i\)-th principal width} of \(\Omega\), and every \(N\)-tuple in \(V^{(N)}(\Omega)\) is called a set of \emph{principal directions} of \(\Omega\).
The \emph{relative width} \(\wrel(\Omega)\) of \(\Omega\) is the ratio of its first principal width over its second principal width, as in~\eqref{eq:rel-width}.
\end{definition}

All the infima above are attained, see~\cite[Rem.~4.2]{CLS26}, so that the definition is well-posed, and up to an isometry one can always assume \(\nu^{(i)}=e_i\), see~\cite[Rem.~4.4]{CLS26}.
Whenever the set \(\Omega\) is fixed, we shall simply write \(w^{(i)}\) and \(\nu^{(i)}\), dropping the explicit dependence on \(\Omega\).

\begin{lemma}
\label{lem:widths}
Let \(\Omega\in\BK^N\) with principal widths \(w^{(1)},\dots,w^{(N)}\) and principal directions \(\nu^{(1)},\dots,\nu^{(N)}\).
Then, the following hold.
\begin{enumerate}[label=(\roman*)]
\item
\label{item:widths-monotone}
\(w^{(1)}\le w^{(2)}\le\cdots\le w^{(N)}\).
\item
\label{item:widths-box}
Up to a rigid motion, \(\nu^{(i)}=e_i\) for all \(i\) and \(\Omega\subset\prod_{i=1}^N(0,w^{(i)})\).
In particular, \(\Omega\) lies in a slab of width \(w^{(1)}\) orthogonal to \(\nu^{(1)}\), and
\[
\diam(\Omega)\le\left(\sum_{i=1}^N(w^{(i)})^2\right)^{1/2}.
\]
\item
\label{item:widths-slices}
If \(u\in\mathbb{S}^{N-1}\) and \(u\perp\nu^{(1)},\dots,\nu^{(i-1)}\), then \(w_u(\Omega)\ge w^{(i)}\).
\item
\label{item:widths-scaling}
\(w^{(i)}(x_0+t\Omega)=t\,w^{(i)}(\Omega)\) for \(x_0\in\R^N\) and \(t>0\), so that \(\wrel(\,\cdot\,)\) is invariant under rigid motions and dilations.
\end{enumerate}
\end{lemma}

Points~\ref{item:widths-monotone} and~\ref{item:widths-box} are proved in~\cite[Prop.~4.5]{CLS26}, while point~\ref{item:widths-scaling} trivially follows from the corresponding properties of directional widths.
As for point~\ref{item:widths-slices}, by construction the truncation \((\nu^{(1)},\dots,\nu^{(i-1)})\) belongs to \(V^{(i-1)}(\Omega)\), hence \(u\) is an admissible competitor in the infimum defining \(w^{(i)}\).

The principal widths are related to the successive diameters introduced by Betke and Henk in~\cite[Def.~1.1]{BH92}, which they used to estimate the volume and the intrinsic volumes of convex bodies.
Namely, denoting by \(D_i(\Omega)\) the minimal diameter of the orthogonal projections of \(\Omega\) onto \(i\)-dimensional linear subspaces (denoted by \(D_i^\pi\) in~\cite{BH92}), one has
\[
w^{(i)}(\Omega)
\le
D_i(\Omega)
\le
\sqrt i\,w^{(i)}(\Omega),
\qquad
i=1,\dots,N.
\]
Indeed, the upper bound follows by projecting onto \(\vspan\langle\nu^{(1)},\dots,\nu^{(i)}\rangle\) and by \cref{lem:widths}\ref{item:widths-monotone} and~\ref{item:widths-box}.
As for the lower bound, every \(i\)-dimensional linear subspace \(M\) contains a unit vector \(u\) orthogonal to \(\nu^{(1)},\dots,\nu^{(i-1)}\), and the width of the projection of \(\Omega\) onto \(M\) in the direction \(u\) equals \(w_u(\Omega)\), which is at least \(w^{(i)}\) by \cref{lem:widths}\ref{item:widths-slices}.
In particular, as \(D_1(\Omega)=w^{(1)}(\Omega)\), the relative width is comparable to the ratio of the first two successive diameters, namely
\begin{equation}
\label{eq:wrel-BH}
\frac{\wrel(\Omega)}{\sqrt2}
\le
\frac{D_1(\Omega)}{D_2(\Omega)}
\le
\wrel(\Omega).
\end{equation}

For a suitable set of principal directions, each principal width is realized by a pair of points of the closure of \(\Omega\); note that in~\cite{CLS26}, where the lemma has been proved, sets are taken closed.

\begin{lemma}[{\cite[Prop.~4.7]{CLS26}}]
\label{lem:realization}
Let \(\Omega\in\BK^N\).
Then, there exists a set of principal directions \((\nu^{(1)},\dots,\nu^{(N)})\) of \(\Omega\) such that, for every \(i=1,\dots,N\), there exist \(z_i^+,z_i^-\in\overline{\Omega}\) with
\begin{equation}
\label{eq:realization}
z_i^+-z_i^-
\in
\vspan\langle\nu^{(1)},\dots,\nu^{(i)}\rangle
\qquad
\text{and}
\qquad
\langle z_i^+-z_i^-,\nu^{(i)}\rangle
=
w^{(i)}.
\end{equation}
In particular, \(z_1^+-z_1^-=w^{(1)}\,\nu^{(1)}\).
\end{lemma}

\begin{lemma}[Widths of projections]
\label{lem:proj}
Let \(\Omega\in\BK^N\), let \(M\subset \R^N\) be a linear subspace, and let \(\pi_M\) be the orthogonal projection onto \(M\).
Then,
\begin{equation}
\label{eq:widths-slices}
w_u(\pi_M(\Omega))
=
w_u(\Omega),
\qquad
\forall\,u\in M\cap\mathbb{S}^{N-1}.
\end{equation}
Moreover, if \(M=\vspan\langle\nu^{(1)},\dots,\nu^{(j)}\rangle^\perp\) with \(1\le j<N\), then \(\pi_M(\Omega)\in\BK^{N-j}\) and
\begin{equation}
\label{eq:rho-w-slices}
w^{(1)}\big(\pi_M(\Omega)\big)
\ge
w^{(j+1)}(\Omega),
\qquad
\rho\big(\pi_M(\Omega)\big)
\ge
\frac{w^{(j+1)}(\Omega)}{2(N-j)}.
\end{equation}
\end{lemma}

\begin{proof}
Given any \(v\in M\) and \(z\in\R^N\), one has \(\langle v,\pi_M(z)\rangle=\langle v,z\rangle\).
Therefore, we have \(\sigma_{\pi_M(\Omega)}(\pm v)=\sigma_\Omega(\pm v)\), and~\eqref{eq:widths-slices} follows.

Let now \(M=\vspan\langle\nu^{(1)},\dots,\nu^{(j)}\rangle^\perp\).
Since \(M\) has dimension \(N-j\) and \(\pi_M\) is an open linear surjection onto \(M\), the set \(\pi_M(\Omega)\) is open, bounded, convex, and of full dimension in \(M\), \emph{i.e.}, \(\pi_M(\Omega)\in\BK^{N-j}\).
Every unit vector \(u\in M\) is orthogonal to \(\nu^{(1)},\dots,\nu^{(j)}\), so that, by \cref{lem:widths}\ref{item:widths-slices} and by~\eqref{eq:widths-slices}, we have
\[
w_u(\pi_M(\Omega))
=
w_u(\Omega)
\ge
w^{(j+1)}(\Omega),
\qquad
\forall\,u\in M\cap\mathbb{S}^{N-1}.
\]
Taking the infimum over \(u\) gives the first inequality in~\eqref{eq:rho-w-slices}, and the second one then follows from \cref{lem:rho-w} applied in dimension \(N-j\).
\end{proof}

Unlike directional widths, the second principal width is not monotone with respect to set inclusion, as a thin rectangle along a diagonal of the unit square shows, but it is almost monotone.

\begin{lemma}
\label{lem:w2-mono}
Let \(k\ge2\) and \(K,K'\in\BK^k\) with \(K\subseteq K'\).
Then,
\[
w^{(2)}(K)
\le
\sqrt2\,w^{(2)}(K').
\]
\end{lemma}

\begin{proof}
Let \(\nu_K\) be a first principal direction of \(K\), and let \(\nu^{(1)}_{K'},\nu^{(2)}_{K'}\) be the first two vectors of a set of principal directions of \(K'\).
The plane \(\vspan\langle\nu^{(1)}_{K'},\nu^{(2)}_{K'}\rangle\) contains a unit vector \(u=\xi_1\nu^{(1)}_{K'}+\xi_2\nu^{(2)}_{K'}\) orthogonal to \(\nu_K\).
By \cref{lem:widths}\ref{item:widths-slices} applied to \(K\), and by the monotonicity of directional widths, we have
\[
w^{(2)}(K)
\le
w_u(K)
\le
w_u(K').
\]
Let \(s_i\in\{-1,1\}\) be such that \(\xi_i=s_i|\xi_i|\), for \(i=1,2\).
By the subadditivity and the positive homogeneity of the support function, we have
\[
\sigma_{K'}(\pm u)
\le
|\xi_1|\,\sigma_{K'}\big(\pm s_1\nu^{(1)}_{K'}\big)+|\xi_2|\,\sigma_{K'}\big(\pm s_2\nu^{(2)}_{K'}\big).
\]
Summing these two inequalities, and recalling that \(w_\nu(K')=\sigma_{K'}(\nu)+\sigma_{K'}(-\nu)\) for every \(\nu\in\mathbb{S}^{k-1}\) and that \(w_{\nu^{(i)}_{K'}}(K')=w^{(i)}(K')\), we get
\[
w_u(K')
\le
|\xi_1|\,w^{(1)}(K')+|\xi_2|\,w^{(2)}(K').
\]
Finally, since \(w^{(1)}(K')\le w^{(2)}(K')\) and, by the Cauchy--Schwarz inequality, \(|\xi_1|+|\xi_2|\le\sqrt2\,(\xi_1^2+\xi_2^2)^{1/2}=\sqrt2\), we conclude that
\[
w_u(K')
\le
\big(|\xi_1|+|\xi_2|\big)\,w^{(2)}(K')
\le
\sqrt2\,w^{(2)}(K').
\qedhere
\]
\end{proof}

The constant \(\sqrt2\) in \cref{lem:w2-mono} is optimal, as one sees by taking as \(K'\) a square, and as \(K\) a thin rectangle along one of its diagonals.

\subsection{Quermassintegrals and principal widths}
\label{sec:quermass}
We recall that the quermassintegrals \(W_0(K),\dots,W_k(K)\) of a nonempty, bounded, convex set \(K\subset\R^k\) are the coefficients of the Steiner formula
\begin{equation}
\label{eq:steiner}
|K+rB|
=
\sum_{j=0}^k\binom kj\,W_j(K)\,r^j,
\qquad
\forall\,r\ge0,
\end{equation}
where \(B\) is the closed unit ball, see~\cite[Eq.~(4.8)]{Sch14book}.
In particular, \(W_0(K)=|K|\), \(\Per(K)=k\,W_1(K)\) if \(K\in\BK^k\), and \(W_k(K)=\kappa_k\), where \(\kappa_j\) is the volume of the unit ball of \(\R^j\).
Since \(|(x+tK)+rB|=t^k\,|K+(r/t)B|\) for every \(x\in\R^k\) and \(t>0\), comparing the coefficients in~\eqref{eq:steiner} shows that \(W_j\) is translation invariant and positively homogeneous of degree \(k-j\).
Moreover, \(W_j\) is monotone with respect to set inclusion, as it is a mixed volume, see~\cite[Eqs.~(5.25) and~(5.31)]{Sch14book}.
Finally, if \(F\) is a compact, convex set of dimension \(j\le k\), then
\begin{equation}
\label{eq:W-V}
W_{k-j}(F)
=
\frac{\kappa_{k-j}}{\binom kj}\,\H^j(F),
\end{equation}
by~\cite[Eq.~(4.9)]{Sch14book} and since the \(j\)-th intrinsic volume of a \(j\)-dimensional convex body is its \(j\)-dimensional measure, see~\cite[p.~214]{Sch14book}.

The following comparison between the first two quermassintegrals, in terms of the second principal width, is the key geometric ingredient in the proof of \cref{thm:qrc}.

\begin{lemma}
\label{lem:W1W2}
For every \(K\in\BK^k\), with \(k\ge2\), one has
\[
W_1(K)
\le
C_k\,w^{(2)}(K)\,W_2(K),
\qquad
\text{where }
\,
C_k
\eqdef
\frac{k(k-1)(k-2)^{k-2}}{\pi},
\]
with the convention \(0^0=1\).
\end{lemma}

\begin{proof}
Let \(w^{(i)}\) be the principal widths of \(K\), and let \((\nu^{(1)},\dots,\nu^{(k)})\) and \(z_i^\pm\in\overline K\) be given by \cref{lem:realization}.
We bound \(W_1(K)\) from above and \(W_2(K)\) from below.

On the one hand, by \cref{lem:widths}\ref{item:widths-box}, up to a rigid motion \(K\) is contained in the box \(Q=\prod_{i=1}^k(0,w^{(i)})\).
Since \(W_1\) is monotone, \(\Per(Q)=2\sum_i\prod_{j\neq i}w^{(j)}\), and \(w^{(1)}\le w^{(i)}\) for all \(i\), we get
\begin{equation}
\label{eq:W1-upper-bound}
W_1(K)
\le
W_1(Q)
=
\frac{\Per(Q)}{k}
=
\frac2k\sum_{i=1}^k\prod_{j\neq i}w^{(j)}
\le
2\prod_{j=2}^kw^{(j)}.
\end{equation}

On the other hand, if \(k=2\), then \(W_2(K)=\kappa_2=\pi\), and the claim follows.
Let now \(k\ge3\).
Since \(\overline K\) is convex, it contains the Minkowski average
\[
F
\eqdef
\frac{1}{k-2}\sum_{i=3}^k\,[z_i^-,z_i^+]
=
\left\{
\frac1{k-2}\sum_{i=3}^k a_i : a_i\in [z_i^-,z_i^+]
\right\},
\]
where \([z_i^-,z_i^+]\) denotes the segment with endpoints \(z_i^\pm\).
For \(i=3,\dots,k\), let \(v_i\eqdef z_i^+-z_i^-\), and let \(\pi'\) be the orthogonal projection onto \(\vspan\langle\nu^{(3)},\dots,\nu^{(k)}\rangle\).
For \(i,j\ge3\), one has \(\langle\pi'(v_i),\nu^{(j)}\rangle=\langle v_i,\nu^{(j)}\rangle\), which by~\eqref{eq:realization} vanishes for \(j>i\) and equals \(w^{(i)}\) for \(j=i\).
Hence, the coordinates of \(\pi'(v_3),\dots,\pi'(v_k)\) with respect to the orthonormal basis \(\nu^{(3)},\dots,\nu^{(k)}\) form a triangular matrix with determinant \(\prod_{i=3}^kw^{(i)}>0\), and in particular \(v_3,\dots,v_k\) are linearly independent.
Writing \(a_i=z_i^-+t_i\,v_i\) with \(t_i\in[0,1]\), we have
\[
F
=
c+\bigg\{\frac1{k-2}\sum_{i=3}^kt_i\,v_i\,:\,t_3,\dots,t_k\in[0,1]\bigg\},
\qquad
c\eqdef\frac1{k-2}\sum_{i=3}^kz_i^-,
\]
so that \(F\) is a \((k-2)\)-dimensional parallelotope, and \(\pi'(F)\) is a translate of the image of the cube \([0,1]^{k-2}\) through the linear map \(t\mapsto\frac1{k-2}\sum_{i=3}^kt_i\,\pi'(v_i)\), whose determinant is \((k-2)^{-(k-2)}\prod_{i=3}^kw^{(i)}\).
Therefore, since orthogonal projections do not increase the \((k-2)\)-dimensional measure, we get
\[
\H^{k-2}(F)
\ge
\H^{k-2}\big(\pi'(F)\big)
=
\frac{1}{(k-2)^{k-2}}\prod_{i=3}^kw^{(i)}.
\]
Thus, by the monotonicity of \(W_2\) and by~\eqref{eq:W-V} with \(j=k-2\), we get
\[
W_2(K)
\ge
W_2(F)
=
\frac{2\pi}{k(k-1)}\,\H^{k-2}(F)
\ge
\frac{2\pi}{k(k-1)(k-2)^{k-2}}\prod_{i=3}^kw^{(i)}.
\]
The claim now follows by combining the above bound with the one in~\eqref{eq:W1-upper-bound}.
\end{proof}

\subsection{Fibers of a convex body}
Throughout this subsection, \(N\ge2\), \(\Omega\) is fixed in \(\BK^N\) and it has principal widths \(w^{(i)}\).
Up to a rigid motion, we can assume that \((e_1,\dots,e_N)\) is a set of principal directions of \(\Omega\) as in \cref{lem:realization}, that is, \(\nu^{(i)}=e_i\) for all \(i\).
We split \(\R^N=X\times Y\), where \(X=\vspan\langle e_1\rangle\cong\R\) and \(Y=X^\perp\cong\R^{N-1}\), we write points as \(z=(x,y)\in X\times Y\), and we denote by \(\pi_Y\) the orthogonal projection onto \(Y\).
For \(y\in\pi_Y(\Omega)\), we let the fiber of \(\Omega\) over \(y\) be
\[
\Omega_y=\{\,x\in X\,:\,(x,y)\in\Omega\,\}.
\]
For all fixed \(y\), we denote by
\[
u^+(y)=\sup\Omega_y,
\quad
u^-(y)=\inf\Omega_y,
\quad
\tau(y)=\H^1(\Omega_y).
\]
As the next lemma shows, the fiber \(\Omega_y\) is an open segment, \(u^\pm(y)\) are its endpoints, and \(\tau(y)\) is its length.

\begin{lemma}[Structure of the fibers]
\label{lem:fibers}
Let \(\Omega\in\BK^N\) with \(N\ge2\).
Then, the following hold.
\begin{enumerate}[label=(\roman*)]
\item
\label{item:fibers-proj}
\(\pi_Y(\Omega)\in\BK^{N-1}\), and \(\Omega_y=(u^-(y),u^+(y))\) for every \(y\in\pi_Y(\Omega)\).
\item
\label{item:fibers-concave}
\(u^+\) is concave and \(u^-\) is convex on \(\pi_Y(\Omega)\).
Moreover, up to a translation along \(X\), one has
\[
0
\le
u^-(y)
<
u^+(y)
\le
w^{(1)}(\Omega),
\qquad
\forall\,y\in\pi_Y(\Omega),
\]
so that \(0<\tau\le w^{(1)}(\Omega)\).
\item
\label{item:fibers-full}
There exists \(\bar y\in\overline{\pi_Y(\Omega)}\) such that, for every \(y\in\pi_Y(\Omega)\) and every \(s\in(0,1)\), the point \((1-s)\bar y+s\,y\) belongs to \(\pi_Y(\Omega)\) and
\begin{equation}
\label{eq:fibers}
\tau\big((1-s)\bar y+s\,y\big)
\ge
(1-s)\,w^{(1)}(\Omega).
\end{equation}
\end{enumerate}
In particular, \(\sup_{\pi_Y(\Omega)}\tau=w^{(1)}(\Omega)\).
\end{lemma}

\begin{proof}
Point~\ref{item:fibers-proj} is clear, as \(\pi_Y(\Omega)\) is the image of a bounded, open, convex set of full dimension through a linear surjection, while \(\Omega_y\) is a bounded, open, convex subset of \(X\cong\R\), hence an interval.

As for point~\ref{item:fibers-concave}, the convexity properties of \(u^+\) and \(u^-\) are standard facts, see~\cite[Thm.~5.3]{Roc70book}.
By \cref{lem:widths}\ref{item:widths-box}, up to a translation along \(X\) we have
\[
\Omega
\subset
\big(0,w^{(1)}(\Omega)\big)\times Y,
\]
so that \(\Omega_y\subset(0,w^{(1)}(\Omega))\) for every \(y\in\pi_Y(\Omega)\).
As \(\Omega_y\) is a nonempty open interval, this gives \(0\le u^-(y)<u^+(y)\le w^{(1)}(\Omega)\), and the bound on \(\tau\) follows at once.

We now turn our attention to point~\ref{item:fibers-full}.
Let \(z^\pm=z_1^\pm\) be given by \cref{lem:realization}, so that \(z^+-z^-=w^{(1)}e_1\), and set
\[
\bar y
\eqdef
\pi_Y(z^+)
=
\pi_Y(z^-)
\in
\overline{\pi_Y(\Omega)}.
\]
Fix \(y\in\pi_Y(\Omega)\), pick \(x_1\in\Omega_y\), and for \(s\in(0,1)\) let
\[
z^\pm_s=(1-s)z^\pm+s(x_1,y).
\]
Since \(\Omega\) is open and convex, \(z^\pm\in\overline\Omega\), and \((x_1,y)\in\Omega\), we have \(z^\pm_s\in\Omega\), see~\cite[Thm.~6.1]{Roc70book}.
Both points project onto \((1-s)\bar y+s\,y\), which therefore belongs to \(\pi_Y(\Omega)\), and their \(X\)-coordinates differ by \((1-s)w^{(1)}\).
As the fiber over \((1-s)\bar y+s\,y\) is an interval containing both these coordinates,~\eqref{eq:fibers} follows.
Letting \(s\to0^+\), we get \(\sup\tau\ge w^{(1)}\), while the opposite inequality follows from point~\ref{item:fibers-concave}.
\end{proof}

The second principal width controls the size of the region where the fibers are nearly full, and this is the core of the proof of the sufficiency.

\begin{lemma}[Nearly full fibers]
\label{lem:full-fibers}
Let \(\Omega\in\BK^N\) with \(N\ge2\) and \(w^{(1)}(\Omega)=1\), placed, up to a rigid motion, so that \((e_1,\dots,e_N)\) is a set of principal directions of \(\Omega\) as in \cref{lem:realization}, and translated along \(X\) as in \cref{lem:fibers}\ref{item:fibers-concave}, and let \(\rho_Y\eqdef\rho(\pi_Y(\Omega))\).
Then
\begin{equation}
\label{eq:rho}
\rho_Y
\ge
\frac{w^{(2)}(\Omega)}{2(N-1)}.
\end{equation}
Moreover, for every \(s\in(0,1)\) there exists \(y_s\in\pi_Y(\Omega)\) such that
\begin{equation}
\label{eq:tauA}
B_{s\rho_Y}(y_s)
\subset \pi_Y(\Omega)
\qquad
\text{and}
\qquad
\tau
\ge
1-s
\quad
\text{on }
B_{s\rho_Y}(y_s),
\end{equation}
and, consequently,
\begin{equation}
\label{eq:cyl-in}
(s,1-s)\times B_{s\rho_Y}(y_s)
\subset
\Omega
\subset
(0,1)\times Y.
\end{equation}
\end{lemma}

\begin{proof}
Inequality~\eqref{eq:rho} is \cref{lem:proj} with \(j=1\) and \(M=Y\).
By \cref{lem:fibers}\ref{item:fibers-proj}, \(\pi_Y(\Omega)\in\BK^{N-1}\), thus there exists an \((N-1)\)-dimensional ball \(B_{\rho_Y}(y_0)\subset \pi_Y(\Omega)\).
Let \(\bar y\in\overline{\pi_Y(\Omega)}\) be given by \cref{lem:fibers}\ref{item:fibers-full}, and set \(y_s=(1-s)\bar y+s\,y_0\).
The homothety \(\Phi_s(y)\eqdef(1-s)\,\bar y+s\,y\) maps \(B_{\rho_Y}(y_0)\) onto \(B_{s\rho_Y}(y_s)\), so that every \(\eta\in B_{s\rho_Y}(y_s)\) can be written as \(\eta=\Phi_s(y)\), with \(y\in B_{\rho_Y}(y_0)\subset\pi_Y(\Omega)\).
Applying \cref{lem:fibers}\ref{item:fibers-full} with this \(y\), we get \(\eta\in\pi_Y(\Omega)\) and \(\tau(\eta)\ge1-s\), that is,~\eqref{eq:tauA}.
Finally, the second inclusion in~\eqref{eq:cyl-in} is \cref{lem:fibers}\ref{item:fibers-concave}, and, as \(0\le u^-<u^+\le1\) and \(u^+-u^-=\tau\ge1-s\) on \(B_{s\rho_Y}(y_s)\), we have \(u^-\le s\) and \(u^+\ge1-s\) there, which gives the first one.
\end{proof}

As a consequence, the relative width can be read off from the cylinders inscribed in \(\Omega\).
We recall from \cref{sec:intro} that, for \(t\in(0,1)\), \(R_\Omega(t)\) is the supremum of the radii \(R>0\) such that \(\Omega/w^{(1)}(\Omega)\) contains, up to a rigid motion, the cylinder \((0,1-t)\times B_R\), of height \(1-t\) over an \((N-1)\)-dimensional ball of radius \(R\), with \(R_\Omega(t)=0\) if there is none, see~\eqref{eq:R-def}, and that the cylinder defect of \(\Omega\) is
\[
\varepsilon(\Omega)
=
\inf\Big\{\,t\in(0,1)\,:\,R_\Omega(t)\ge\frac1t\,\Big\},
\]
with \(\varepsilon(\Omega)=1\) if the set is empty, see~\eqref{eq:eps-def}.
Both quantities are invariant under rigid motions and dilations.
In what follows, \(d_H\) denotes the Hausdorff distance, \(S\eqdef(0,1)\times\R^{N-1}\), and we say that a sequence of open sets \(U_n\) converges \emph{locally in the Hausdorff sense} to an open set \(U\) if
\[
d_H\Big(\overline{U_n}\cap\overline{B_r},\,\overline U\cap\overline{B_r}\Big)
\longrightarrow
0,
\qquad
\forall\,r>0.
\]

\begin{proposition}[Cylinders and relative width]
\label{prop:slab}
Let \(N\ge2\) and \(\Omega\in\BK^N\).
Then
\begin{equation}
\label{eq:RO-bounds}
\frac{t}{4(N-1)\,\wrel(\Omega)}
\le
R_\Omega(t)
\le
\frac{2}{\wrel(\Omega)},
\qquad
\forall\,t\in(0,1),
\end{equation}
and
\begin{equation}
\label{eq:eps-wrel}
\frac{\wrel(\Omega)}{2}
\le
\varepsilon(\Omega)
\le
2\sqrt{(N-1)\,\wrel(\Omega)}.
\end{equation}
Moreover, a sequence \((\Omega_n)_n\subset\BK^N\) with \(w^{(1)}(\Omega_n)=1\) satisfies \(\wrel(\Omega_n)\to0\) if and only if there exist rigid motions \(g_n\) such that \(g_n(\Omega_n)\) converges to the slab \(S\) locally in the Hausdorff sense.
\end{proposition}

\begin{proof}
All the quantities involved are invariant under dilations, so that we may assume \(w^{(1)}(\Omega)=1\), whence \(w^{(2)}(\Omega)=1/\wrel(\Omega)\).

Let \(t\in(0,1)\), and let \(\rho_Y\) and \(y_{t/2}\) be given by \cref{lem:full-fibers} with \(s=t/2\).
By~\eqref{eq:cyl-in},
\[
\left(\frac t2,1-\frac t2\right)\times B_{\frac{t\rho_Y}2}(y_{t/2})
\subset
\Omega.
\]
The cylinder on the left-hand side has height \(1-t\), and its radius satisfies
\[
\frac{t\rho_Y}2\ge \frac{t}{4(N-1)\wrel(\Omega)}
\]
by~\eqref{eq:rho}, which, by the definition~\eqref{eq:R-def} of \(R_\Omega(t)\), gives the lower bound in~\eqref{eq:RO-bounds}.
As for the upper bound, since radii \(R\) with \(R^2<\frac43\) satisfy \(R<2\le2/\wrel(\Omega)\), it is enough to show that \(w^{(2)}(\Omega)\ge R\) whenever, up to a rigid motion, \(\Omega\) contains the cylinder \(C\eqdef(0,1-t)\times B_R\), with \(R^2\ge\frac43\).
As widths are invariant under rigid motions, we may directly assume that \(C\subset\Omega\).
For every \(\nu=(\nu_1,\nu')\in\mathbb{S}^{N-1}\), since widths are monotone with respect to inclusion, and by~\eqref{eq:product-widths} applied to \(C=(0,1-t)\times B_R\), whose factors have widths \(1-t\) and \(2R\) in every direction, we have
\begin{equation}
\label{eq:width-cylinder}
w_\nu(\Omega)
\ge
w_\nu(C)
=
(1-t)|\nu_1|+2R|\nu'|
\ge
2R|\nu'|.
\end{equation}
Let \(\nu^{(1)}\) be a first principal direction of \(\Omega\).
Since \(w_{\nu^{(1)}}(\Omega)=1\), inequality~\eqref{eq:width-cylinder} gives \(|(\nu^{(1)})'|\le1/(2R)\), so that, recalling that \(R^2\ge 4/3\), we have
\[
|\nu^{(1)}_1|
=
\sqrt{1-((\nu^{(1)})')^2}
\ge
\frac12.
\]
If \(\nu\in\mathbb{S}^{N-1}\) and \(\nu\perp\nu^{(1)}\), then \(|\nu_1|\,|\nu^{(1)}_1|=|\langle\nu',(\nu^{(1)})'\rangle|\le1/(2R)\), so that \(|\nu_1|\le1/R\).
Therefore,~\eqref{eq:width-cylinder} gives
\[
w_\nu(\Omega)\ge2\sqrt{R^2-1}\ge R,
\qquad
\forall \nu \perp \nu^{(1)}.
\]
Taking the infimum on such \(\nu\) yields \(w^{(2)}(\Omega)\ge R\), and~\eqref{eq:RO-bounds} is proved.

As for~\eqref{eq:eps-wrel}, let \(t\eqdef2\sqrt{(N-1)\wrel(\Omega)}\).
If \(t<1\), then \(R_\Omega(t)\ge1/t\) by~\eqref{eq:RO-bounds}, so that, by its very definition~\eqref{eq:eps-def}, \(\varepsilon(\Omega)\le t\).
If otherwise \(t\ge1\), then \(\varepsilon(\Omega)\le1\le t\), so that, in both cases the upper bound in~\eqref{eq:eps-wrel} is proved.
Concerning the lower bound, if the set in~\eqref{eq:eps-def} is empty, then \(\varepsilon(\Omega)=1\ge\wrel(\Omega)/2\), as \(\wrel(\Omega)\le1\).
Otherwise, every \(t\) in it satisfies \(1/t\le R_\Omega(t)\le2/\wrel(\Omega)\) by~\eqref{eq:RO-bounds}, that is, \(t\ge\wrel(\Omega)/2\), and taking the infimum gives \(\varepsilon(\Omega)\ge\wrel(\Omega)/2\).

Finally, let \((\Omega_n)_n\) be as in the statement.
Assume first that \(\wrel(\Omega_n)\to0\), let \(s_n\eqdef\sqrt{\wrel(\Omega_n)}\), which is smaller than \(\frac12\) for \(n\) large, and let \(\rho_{Y,n}\) and \(y_{s_n}\) be given by \cref{lem:full-fibers} applied to \(\Omega_n\) with \(s=s_n\).
Let \(g_n\) be the rigid motion which brings \(\Omega_n\) into the position of \cref{lem:full-fibers}, followed by the translation mapping \((0,y_{s_n})\) to the origin.
By~\eqref{eq:cyl-in} and~\eqref{eq:rho}, we have
\[
(s_n,1-s_n)\times B_{R_n}
\subset
g_n(\Omega_n)
\subset
S,
\qquad
\text{with }
R_n
\eqdef
s_n\rho_{Y,n}
\to
+\infty.
\]
Fix \(r>0\) and set
\begin{equation}
\label{eq:bodies-for-dH}
K_n
\eqdef
\overline{g_n(\Omega_n)}\cap\overline{B_r}
\subseteq
\overline S\cap\overline{B_r}
=\vcentcolon
K.
\end{equation}
Let \(a\eqdef\min\{r,\frac12\}\), and let \(n\) be so large that \(R_n\ge r\) and \(s_n\le a/2\).
Denoting by \(\alpha_n\eqdef1-s_n/a\in[\frac12,1)\), we let \(\Psi_n\) be the homothety of center \((a,0)\) and ratio \(\alpha_n\), namely
\[
\Psi_n(x,y)
\eqdef
(a,0)+\alpha_n\big((x,y)-(a,0)\big)
=
\big(s_n+\alpha_nx,\,\alpha_ny\big),
\]
where we used \(a(1-\alpha_n)=s_n\).
Every \((x,y)\in K\) satisfies \(x\in[0,1]\) and \(|y|\le r\).
In the first variable, \(\Psi_n\) maps \([0,1]\) onto \([s_n,s_n+\alpha_n]\subset [s_n, 1-s_n]\).
In the second variable, \(|\alpha_ny|\le|y|\le r\le R_n\).
Hence,
\[
\Psi_n(K)
\subseteq
[s_n,1-s_n]\times\overline{B_{R_n}}
\subseteq
\overline{g_n(\Omega_n)}.
\]
Moreover, for every \(z\in K\), we have \(\Psi_n(z)=(s_n,0)+\alpha_nz\), so that, as \(a\le r\),
\[
|\Psi_n(z)|
\le
s_n+\alpha_nr
=
r-s_n\Big(\frac ra-1\Big)
\le
r,
\]
whence \(\Psi_n(K)\subseteq K_n\), and
\[
|\Psi_n(z)-z|
=
(1-\alpha_n)\,|z-(a,0)|
\le
\frac{s_n}{a}\,(r+a).
\]
Since \(K_n\subseteq K\), and every \(z\in K\) lies at distance at most \((s_n/a)(r+a)\) from \(\Psi_n(z)\in K_n\), we conclude that \(d_H(K_n,K)\le(s_n/a)(r+a)\to0\).

Conversely, let \(g_n\) be rigid motions such that \(g_n(\Omega_n)\) converges to \(S\) locally in the Hausdorff sense.
As \(\wrel\) is invariant under rigid motions, we can assume \(g_n=\mathrm{Id}\).
Fix \(R\ge2\), let \(r\eqdef R+1\), let \(K_n\) and \(K\) be as in~\eqref{eq:bodies-for-dH}, and let \(n\) be so large that
\[
d_n\eqdef d_H(K_n,K)<\frac14.
\]
Let \(z\in[\frac14,\frac34]\times\overline{B_R}\).
As \(d_n<\frac14\) and \(|z|+d_n<\frac34+R+\frac14=r\), we have \(z+d_nu\in K\) for every \(u\in\mathbb{S}^{N-1}\), so that \(\langle z,u\rangle+d_n\le\sigma_K(u)\).
Moreover, as \(d_H(K_n,K)=d_n\), every point of \(K\) lies within distance \(d_n\) from \(K_n\), whence \(\sigma_K(u)\le\sigma_{K_n}(u)+d_n\).
Hence, \(\langle z,u\rangle\le\sigma_{K_n}(u)\) for every \(u\in\mathbb{S}^{N-1}\), and, as the closed convex set \(K_n\) is the intersection of the half-spaces \(\{\langle\,\cdot\,,u\rangle\le\sigma_{K_n}(u)\}\), we get \(z\in K_n\).
Hence, \([\frac14,\frac34]\times\overline{B_R}\subseteq K_n\subseteq\overline{\Omega_n}\), and, as \(\Omega_n\) is open and convex, it is the interior of its closure, so that \(\Omega_n\) contains the cylinder \((\frac14,\frac34)\times B_R\), of height \(\frac12\).
Owing to~\eqref{eq:RO-bounds}, we finally get \(R\le R_{\Omega_n}(\frac12)\le2/\wrel(\Omega_n)\) for all \(n\) large enough.
As \(R\) is arbitrarily large and independent of \(n\), \(\wrel(\Omega_n)\to0\).
\end{proof}

\begin{remark}[The choice of the rigid motions]
\label{rem:slab-choice}
The choice of the rigid motions in \cref{prop:slab} matters: for the triangles \(T_\omega\) defined in~\eqref{eq:TW} below, normalized to unit minimal width, the local limit around the points at height \(y=\omega/2\) is a slab of width \(1/2\), and around the vertex of the right angle it is a half-slab.
\end{remark}

\subsection{The first eigenvalue of the \texorpdfstring{\(p\)}{p}-Laplacian}
\label{sec:p-prelim}
For \(p\in(1,+\infty)\) and an open, bounded set \(\Omega\subset\R^N\), we let
\[
\lambda_{1,p}(\Omega)
\eqdef
\inf\left\{\,\frac{\int_\Omega|\nabla u|^p\de x}{\int_\Omega|u|^p\de x}\ :\ u\in W^{1,p}_0(\Omega)\setminus\{0\}\,\right\}.
\]
As for \(p=2\), the first eigenvalue is decreasing with respect to set inclusion and \(\lambda_{1,p}(t\Omega)=t^{-p}\lambda_{1,p}(\Omega)\) for every \(t>0\), so that the ratios \(F_{p,q}[\,\cdot\,]\) defined in \cref{sec:intro} are invariant under rigid motions and dilations.

On intervals, one has
\[
\lambda_{1,p}\big((0,\ell)\big)
=
\Big(\frac{\pi_p}{\ell}\Big)^p,
\qquad
\text{where}
\qquad
\pi_p
=
\frac{2\pi(p-1)^{\sfrac1p}}{p\sin(\pi/p)},
\]
see, \emph{e.g.},~\cite[Eq.~(1.2)]{DP26}.
In particular, \(\pi_2=\pi\), and \(F_{p,q}[I]=\pi_p/\pi_q\) for every bounded interval \(I\).
The analog of~\eqref{eq:reverse}, namely
\begin{equation}
\label{eq:reverse-p}
\Fp[\Omega]
<
\frac{\pi_p}{2},
\qquad
\forall\,\Omega\in\BK^N,
\end{equation}
was proved in~\cite[Cor.~4.1]{Bra20}, see also~\cite{DPdBG20}.
We shall also use the Hersch--Protter inequality for the \(p\)-Laplacian, see~\cite[Thm.~1.2]{Bra18}, and also~\cite{DPdBG20,Kaj15}, namely
\begin{equation}
\label{eq:hersch-p}
\lambda_{1,p}(\Omega)
\ge
\left(\frac{\pi_p}{2\rho(\Omega)}\right)^p,
\qquad
\forall\,\Omega\in\BK^N,
\end{equation}
which for \(p=2\) is the lower bound on \(\lambda_1\) in~\eqref{eq:h-rho}.
Both~\eqref{eq:reverse-p} and~\eqref{eq:hersch-p} are instances of a monotonicity property.
For \(\Omega\in\BK^N\) and all \(r\in[1,+\infty]\), we let
\begin{equation}
\label{eq:Lambdar}
\Lambda_r(\Omega)\eqdef\frac{\lambda_{1,r}(\Omega)^{\sfrac1r}}{\pi_r},
\end{equation}
where for \(r=1,+\infty\) we use the conventions of \cref{sec:intro}.
Then, \(F_{p,q}\) and \(\delta_{p,q}\) rewrite as
\begin{equation}
\label{eq:rewriting-F-Lambda}
F_{p,q}=\frac{\pi_p}{\pi_q}\,\frac{\Lambda_p}{\Lambda_q},
\qquad
\text{and }\,
\delta_{p,q}=1-\frac{\Lambda_p}{\Lambda_q},
\end{equation}
so that~\eqref{eq:reverse-p} reads as \(\Lambda_p<\Lambda_1\), and~\eqref{eq:hersch-p} as \(\Lambda_p\ge\Lambda_\infty\).
In particular, for all \(1\le q<r<p\le+\infty\), since \(\Lambda_p/\Lambda_q=(\Lambda_p/\Lambda_r)(\Lambda_r/\Lambda_q)\), one has
\begin{equation}
\label{eq:deficits-product}
1-\delta_{p,q}
=
(1-\delta_{p,r})(1-\delta_{r,q}).
\end{equation}%
By~\cite[Thm.~1.1 and Rem.~6.2]{DP26}, for \(N\ge2\) and \(\Omega\in\BK^N\), the map \(r\mapsto\Lambda_r(\Omega)\) is strictly decreasing on \([1,+\infty]\), and, in terms of the deficits, this is the upper bound~\eqref{eq:reverse-pq-intro} for all pairs \((p,q)\), namely
\begin{equation}
\label{eq:DP-strict}
\delta_{p,q}[\Omega]
>
0,
\qquad
\forall\,1\le q<p\le+\infty,
\quad
\forall\,\Omega\in\BK^N.
\end{equation}
For \(q=1\) and \(p<+\infty\), this is~\eqref{eq:reverse-p}, proved in~\cite[Cor.~4.1]{Bra20}, and, for \(q=1\) and \(p=+\infty\), it follows from it, as \(\Lambda_\infty\le\Lambda_2<\Lambda_1\) by~\eqref{eq:hersch-p} and~\eqref{eq:reverse-p}.
Similarly, for \(1<q<p=+\infty\), it follows from the case \(p<+\infty\), as \(\Lambda_\infty\le\Lambda_r<\Lambda_q\) for every \(r\in(q,+\infty)\), by~\eqref{eq:hersch-p}.
In particular, for \(q=1\) we only use the strict inequality~\eqref{eq:reverse-p}, and not~\cite{DP26}.
Moreover, by~\eqref{eq:hersch-p} with exponent \(p\), and by~\eqref{eq:reverse-p} with exponent \(q\), which become identities when \(p=\infty\) and \(q=1\), respectively, we have \(F_{p,q}[\Omega]\ge\frac{\pi_p}{\pi_q}\big(\rho(\Omega)h(\Omega)\big)^{-1}\), so that, since \(1-1/\xi\le\xi-1\) for every \(\xi>0\), for all \(1\le q<p\le+\infty\) we get
\begin{equation}
\label{eq:deficits}
0
<
\delta_{p,q}[\Omega]
\le
\delta_{\infty,1}[\Omega]
=
1-\frac{1}{\rho(\Omega)h(\Omega)}
\le
\rho(\Omega)h(\Omega)-1.
\end{equation}

Finally, we need an upper bound on the first eigenvalue of a product.
For \(p=2\), separation of variables gives \(\lambda_1(E\times F)=\lambda_1(E)+\lambda_1(F)\), and the following is a substitute for \(p\neq2\).

\begin{lemma}[Eigenvalues of products]
\label{lem:products}
Let \(p\in(1,+\infty)\), and let \(E\subset\R^m\) and \(F\subset\R^n\) be open and bounded.
If \(p\le2\), then
\begin{equation}
\label{eq:products-le2}
\lambda_{1,p}(E\times F)
\le
\lambda_{1,p}(E)+\lambda_{1,p}(F).
\end{equation}
If \(p>2\), then
\begin{equation}
\label{eq:products-ge2}
\lambda_{1,p}(E\times F)
\le
\lambda_{1,p}(E)+C_p\Big(\lambda_{1,p}(E)^{1-\frac2p}\lambda_{1,p}(F)^{\frac2p}+\lambda_{1,p}(F)\Big),
\end{equation}
where \(C_p\eqdef2^{p/2}\max\{1,p/4\}\).
\end{lemma}

\begin{proof}
Let \(\varphi\in W^{1,p}_0(E)\) and \(\psi\in W^{1,p}_0(F)\) be first eigenfunctions of \(E\) and \(F\), which exist since \(E\) and \(F\) are bounded, and let
\[
u(x,y)=\varphi(x)\psi(y)
\in W^{1,p}_0(E\times F).
\]
Denoting by \(\mathcal Q[\,\cdot\,]\) the Rayleigh quotient of a function on the set where its variable lives, we have, by the choice of \(\varphi\) and \(\psi\),
\begin{equation}
\label{eq:rayleighs-split}
\mathcal Q[\varphi]=\lambda_{1,p}(E),
\quad
\mathcal Q[\psi]=\lambda_{1,p}(F),
\quad
\text{and }
\lambda_{1,p}(E\times F)\le \mathcal Q[u].
\end{equation}
Setting \(a=|\nabla\varphi(x)|\,|\psi(y)|\) and \(b=|\varphi(x)|\,|\nabla\psi(y)|\), one has \(|\nabla u|^2=a^2+b^2\), and \(\|u\|_p^p=\|\varphi\|_p^p\,\|\psi\|_p^p\).

If \(p\le2\), the map \(s\mapsto s^{p/2}\) is subadditive on \([0,+\infty)\), so that \(|\nabla u|^p\le a^p+b^p\).
Integrating and dividing by \(\|u\|_p^p\), we get \(\mathcal Q[u]\le \mathcal Q[\varphi]+\mathcal Q[\psi]\), which is~\eqref{eq:products-le2}.

If instead \(p>2\), we first notice that
\begin{equation}
\label{eq:trivial-est}
(1+t^2)^{\frac p2}
\le
1+C_p\big(t^2+t^p\big),
\qquad
\forall\,t\ge0.
\end{equation}
Indeed, for \(t\le1\), the mean value theorem applied to \(s\mapsto s^{p/2}\) on the interval \([1,1+t^2]\subset[1,2]\) gives a point \(\xi\in [1,1+t^2]\) such that
\[
(1+t^2)^{\frac p2}-1
=
D(s^{\frac p2})\big|_{s=\xi}\, t^2
\le\frac p2\,2^{\frac p2-1}\,t^2\le C_p\,t^2,
\]
as \(p>2\), while for \(t\ge1\) one has
\[
(1+t^2)^{\frac p2}\le(2t^2)^{\frac p2}=2^{\frac p2}\,t^p\le C_p\,t^p.
\]
Applying~\eqref{eq:trivial-est} with \(t=b/a\) where \(a>0\), and noticing that \(|\nabla u|^p=b^p\le C_p\,b^p\) where \(a=0\), we get
\begin{equation}
\label{eq:estimate-p>2}
|\nabla u|^p
\le
a^p+C_p\big(a^{p-2}b^2+b^p\big),
\qquad
\text{on } E\times F.
\end{equation}
By H\"older's inequality with exponents \(\frac p{p-2}\) and \(\frac p2\), one has
\[
\int_{E\times F}a^{p-2}b^2\de x\de y
\le
\left(\int_{E\times F}a^p\de x\de y\right)^{1-\frac2p}\left(\int_{E\times F}b^p\de x\de y\right)^{\frac2p}.
\]
Integrating~\eqref{eq:estimate-p>2} on \(E\times F\), exploiting the above inequality, and dividing by \(\|u\|_p^p\), we get
\[
\mathcal Q[u]
\le
\mathcal Q[\varphi]+C_p\Big(\mathcal Q[\varphi]^{1-\frac2p}\mathcal Q[\psi]^{\frac2p}+\mathcal Q[\psi]\Big).
\]
The claim now follows by using~\eqref{eq:rayleighs-split}.
\end{proof}

%%%%%%%%%%%%%%%%%%%%%%%%%
%%%%%%%%%%%%%%%%%%%%%%%%%
%%%%%%%%%%%%%%%%%%%%%%%%%
%%%%%%%%%%%%%%%%%%%%%%%%%

\section{Sufficiency}
\label{sec:suff}
In this section, we prove that a vanishing relative width forces \(\rho h\) to approach \(1\), in any dimension and with an explicit rate.
By~\eqref{eq:deficits}, this implies that a vanishing relative width is a sufficient condition for a sequence of convex bodies to be maximizing for every \(F_{p,q}[\,\cdot\,]\), with \(1\le q<p\le+\infty\), and we show that the rate is sharp for \(q=1\).
The idea is to test \(h(\Omega)\) with an inscribed cylinder, of height close to the minimal width of \(\Omega\), over an \((N-1)\)-dimensional ball whose radius is bounded from below in terms of the second principal width, see \cref{prop:slab}.
This is the main difference with~\cite{CLS26}, where the competitor is an inscribed parallelepiped, which confines~\cite[Thm.~5.1]{CLS26} to \(N=3\) and calls for the rhomboid-like assumption in~\cite[Thm.~5.6]{CLS26}.

\begin{lemma}[Cylinder competitor]
\label{lem:cyl-competitor}
Let \(N\ge2\), \(\Omega\in\BK^N\), and \(t\in(0,\frac12]\), and let \(R_\Omega(t)\) be defined by~\eqref{eq:R-def}.
Then
\begin{equation}
\label{eq:cyl-competitor}
\rho(\Omega)\,h(\Omega)
\le
1+2t+\frac{N-1}{2R_\Omega(t)}.
\end{equation}
\end{lemma}

Prior to the proof, we recall that \(R_\Omega(t)\) represents the largest radius of a cylinder of height \(1-t\) over an \((N-1)\)-dimensional ball which, up to a rigid motion, is contained in \(\Omega/w^{(1)}(\Omega)\).
Further, \(R_\Omega(t)>0\) by the lower bound in~\eqref{eq:RO-bounds}, see \cref{prop:slab}, so that the right-hand side in~\eqref{eq:cyl-competitor} is a well-defined finite number.

\begin{proof}
All the quantities involved are invariant under rigid motions and dilations, so that we may assume \(w^{(1)}(\Omega)=1\).
By the definition~\eqref{eq:R-def} of \(R_\Omega(t)\), and as a cylinder of smaller radius is contained in one of larger radius and same height, for every \(R\in(0,R_\Omega(t))\), up to a rigid motion \(\Omega\) contains the cylinder \((0,1-t)\times B_R\), whose volume is \((1-t)|B_R|\), and whose perimeter is \(2|B_R|+(1-t)\Per(B_R)\).
Testing~\eqref{eq:defh} with this cylinder, and as \(\Per(B_R)=(N-1)|B_R|/R\), we get
\[
h(\Omega)
\le
\frac{2}{1-t}+\frac{N-1}{R},
\]
and, letting \(R\to R_\Omega(t)\), the same holds with \(R_\Omega(t)\) in place of \(R\).
Since \(\rho(\Omega)\le\frac12\) by \cref{lem:rho-w}, and \((1-t)^{-1}\le1+2t\) for \(t\in[0,\frac12]\), multiplying by \(\rho(\Omega)\) gives~\eqref{eq:cyl-competitor}.
\end{proof}

\begin{theorem}[Sufficiency]
\label{thm:sufficiency}
Let \(N\ge2\).
There exists a dimensional constant \(c_N>0\) such that, for any \(\Omega\in\BK^N\), one has
\begin{equation}
\label{eq:suff}
\rho(\Omega)\,h(\Omega)
\le
1+c_N\sqrt{\wrel(\Omega)},
\end{equation}
and, for all \(1\le q<p\le+\infty\),
\begin{equation}
\label{eq:suff-p}
F_{p,q}[\Omega]
\ge
\frac{\pi_p}{\pi_q}\left(1-c_N\sqrt{\wrel(\Omega)}\right).
\end{equation}
In particular, if \((\Omega_n)_n\subset\BK^N\) satisfies \(\wrel(\Omega_n)\to0\), then \(\rho(\Omega_n)h(\Omega_n)\to1\) and \(F_{p,q}[\Omega_n]\to\pi_p/\pi_q\) for all \(1\le q<p\le+\infty\).
\end{theorem}

\begin{remark}
\label{rem:c_N}
For the sake of completeness, we remark that the constant \(c_N\) in the statement of \cref{thm:sufficiency} can be chosen as
\(c_N=2(N-1)\max\{2,N-1\}\), and as \(c_N=4(N-1)\) for convex bodies with \(\wrel(\Omega)\le\frac1{4(N-1)^2}\).
\end{remark}

\begin{proof}[Proof of \cref{thm:sufficiency}]
Since~\eqref{eq:suff-p} follows from~\eqref{eq:suff} and~\eqref{eq:deficits}, it is enough to prove~\eqref{eq:suff}.
If \(\wrel(\Omega)>\frac1{4(N-1)^2}\), then, by~\eqref{eq:h-rho}, we have
\[
\rho(\Omega)\,h(\Omega)-1
\le
N-1
<
2(N-1)^2\sqrt{\wrel(\Omega)}
\le
c_N\sqrt{\wrel(\Omega)},
\]
with \(c_N\) as in \cref{rem:c_N}, which is~\eqref{eq:suff}.
Assume now that \(\wrel(\Omega)\le\frac1{4(N-1)^2}\), and let \(t\eqdef(N-1)\sqrt{\wrel(\Omega)}\in(0,\frac12]\).
By~\eqref{eq:RO-bounds}, we have
\[
R_\Omega(t)
\ge
\frac{t}{4(N-1)\,\wrel(\Omega)}
=
\frac{1}{4\sqrt{\wrel(\Omega)}},
\]
so that \cref{lem:cyl-competitor} gives
\begin{align*}
\rho(\Omega)\,h(\Omega)
&
\le
1+2(N-1)\sqrt{\wrel(\Omega)}+2(N-1)\sqrt{\wrel(\Omega)}
\\
&
=
1+4(N-1)\sqrt{\wrel(\Omega)},
\end{align*}
which implies~\eqref{eq:suff}, as \(4(N-1)\le c_N\), with \(c_N\) as in \cref{rem:c_N}.
The last part of the claim follows from~\eqref{eq:suff} and~\eqref{eq:suff-p}, together with the bounds \(\rho(\Omega)h(\Omega)\ge1\), by~\eqref{eq:h-rho}, and \(F_{p,q}[\Omega]<\pi_p/\pi_q\), by~\eqref{eq:DP-strict}.
\end{proof}

As recalled in the Introduction, \cref{thm:sufficiency} extends~\cite[Thms.~5.1 and~5.6]{CLS26} to every dimension and to every convex body.
Moreover, it extends to any dimension the observation in~\cite[Sect.~7]{DP26} that the sufficient conditions of~\cite{CLS26} carry over to the \(p\)-Laplacian.

\subsection{Sharpness of the exponent}
\label{sec:sharp}
We now show that the exponent \(1/2\) in~\eqref{eq:suff} and~\eqref{eq:suff-p} cannot be improved for \(q=1\), for any \(p\in(1,+\infty)\).
To this aim, we recall the following classical description of the Cheeger constant of a planar convex set from~\cite{KLR06} (see also~\cite{LS20}).

\begin{theorem}[{\cite[Thm.~1]{KLR06}}]
\label{thm:KLR}
Let \(\Sigma\subset\R^2\) be open, bounded, and convex, and for \(t>0\) let
\[
\Sigma^t
=
\{\,x\in\Sigma\,:\,\dist(x,\partial\Sigma)>t\,\}.
\]
Then, there exists a unique \(t_\star>0\) such that \(|\Sigma^{t_\star}|=\pi t_\star^2\), and \(h(\Sigma)=1/t_\star\).
\end{theorem}

For triangles, this yields a closed formula.
Indeed, the inner parallel sets of a triangle are homothetic to it with respect to its incenter, and solving the equation of \cref{thm:KLR} one gets the following.

\begin{lemma}[{\cite[Sect.~4]{KLR06}}]
\label{lem:triangle}
Let \(T\subset\R^2\) be a triangle.
Then,
\begin{equation}
\label{eq:htriangle}
h(T)
=
\frac{\Per(T)+\sqrt{4\pi|T|}}{2|T|}
=
\frac{1}{\rho(T)}+\sqrt{\frac{\pi}{|T|}} .
\end{equation}
\end{lemma}

For \(\omega>1\), we let
\begin{equation}
\label{eq:TW}
T_\omega
\eqdef
\Big\{\,(t,y)\in\R^2\,:\, 0<y<\omega,\ 0<t<1-\frac y\omega\,\Big\}
\end{equation}
be the open right triangle with legs \(1\) and \(\omega\), and for \(N\ge2\) we let
\begin{equation}
\label{eq:OmegaW}
\Omega_\omega
\eqdef
T_\omega\times(0,\omega)^{N-2}\subset\R^N,
\end{equation}
with the convention that \(\Omega_\omega=T_\omega\) when \(N=2\).

\begin{lemma}[Widths of \(\Omega_\omega\)]
\label{lem:widthsW}
For \(N\ge2\) and \(\omega>1\), one has
\[
w^{(1)}(\Omega_\omega)
=
\frac{\omega}{\sqrt{1+\omega^2}}
\qquad
\text{and}
\qquad
\omega
\le
w^{(2)}(\Omega_\omega)
\le
\sqrt{1+\omega^2}.
\]
In particular,
\begin{equation}
\label{eq:wrelW}
\frac{\omega}{1+\omega^2}
\le
\wrel(\Omega_\omega)
\le
\frac{1}{\sqrt{1+\omega^2}}
\le
\frac1\omega .
\end{equation}
\end{lemma}

\begin{proof}
For a triangle, the width in a direction normal to a side equals the corresponding altitude, and the minimal width is the smallest altitude, \emph{i.e.}, the one relative to the longest side.
For \(T_\omega\), the longest side is the hypotenuse, of length \(\sqrt{1+\omega^2}\), so that
\begin{equation}
\label{eq:w1TW}
w^{(1)}(T_\omega)
=
\frac{2|T_\omega|}{\sqrt{1+\omega^2}}
=
\frac{\omega}{\sqrt{1+\omega^2}}
<
1,
\end{equation}
and it is attained only in the direction \(\nu\) normal to the hypotenuse.
The orthogonal direction \(\nu^\perp\) is that of the hypotenuse, and the projection of \(T_\omega\) onto the line containing the hypotenuse is the hypotenuse itself, since the foot of the altitude from the right-angled vertex lies on it.
Hence,
\[
w^{(2)}(T_\omega)
=
w_{\nu^\perp}(T_\omega)
=
\sqrt{1+\omega^2},
\]
which settles the case \(N=2\).

Let now \(N\ge3\), and write any unit vector as \(u=(u',u'')\in\R^2\times\R^{N-2}\).
By~\eqref{eq:product-widths}, we have
\begin{equation}
\label{eq:split-widths}
w_u(\Omega_\omega)
=
|u'|\,w_{u'/|u'|}(T_\omega)+|u''|\,w_{u''/|u''|}\big((0,\omega)^{N-2}\big).
\end{equation}
Since every width of \((0,\omega)^{N-2}\) is at least \(\omega\), which is strictly larger than \(w^{(1)}(T_\omega)\) by~\eqref{eq:w1TW}, and \(|u'|+|u''|\ge|u'|^2+|u''|^2=1\), we get
\[
w_u(\Omega_\omega)
\ge
\big(|u'|+|u''|\big)\,w^{(1)}(T_\omega)
\ge
w^{(1)}(T_\omega),
\]
with equality only at \(u=\pm(\nu,0)\), where \(\nu\) is, as in the first part of the proof, orthogonal to the hypotenuse of \(T_\omega\subset\R^2\).
Hence, \(w^{(1)}(\Omega_\omega)=w^{(1)}(T_\omega)\) and the first principal direction \(\nu^{(1)}\) is \((\nu,0)\), up to the choice of the sign.

Let now \(u=(u',u'')\perp(\nu,0)\).
Thus \(u'\) is parallel to the hypotenuse, so that \(w_{u'/|u'|}(T_\omega)=\sqrt{1+\omega^2}\ge \omega\) whenever \(u'\neq0\).
Therefore, by~\eqref{eq:split-widths}, and once again the trivial inequality \(|u'|+|u''|\ge|u'|^2+|u''|^2=1\), we have
\[
w_u(\Omega_\omega)
\ge
\big(|u'|+|u''|\big)\,\omega
\ge
\omega
\qquad
\forall u\perp \nu^{(1)}=(\nu,0).
\]
Passing to the infimum, we get the claimed lower bound on \(w^{(2)}\).
On the other hand, choosing \(u=(\nu^\perp,0)\) gives \(w_u(\Omega_\omega)=\sqrt{1+\omega^2}\), which provides the claimed upper bound.
\end{proof}

\begin{proposition}[Sharpness of the exponent]
\label{prop:sharp}
Let \(N\ge2\), \(p\in(1,+\infty)\), and let \(\Omega_\omega\) be as in~\eqref{eq:OmegaW}.
There exists \(\omega_0=\omega_0(N,p)\) such that
\begin{equation}
\label{eq:sharp}
\frac{\pi_p}{2}\left(1-\frac{\sqrt\pi}{2} \,\sqrt{\wrel(\Omega_\omega)}\right)
\ge
\Fp[\Omega_\omega],
\qquad
\forall\, \omega\ge \omega_0 .
\end{equation}
Consequently, there exist no \(\zeta>1/2\) and no constant \(C\) such that
\[
\Fp[\Omega]
\ge
\frac{\pi_p}{2}\Big(1-C\,\wrel(\Omega)^{\zeta}\Big)
\]
for all \(\Omega\in\BK^N\) with small enough relative width.
Equivalently, the exponent \(1/2\) in~\eqref{eq:suff-p} is sharp for \(q=1\) and every \(p\in(1,+\infty)\), and, by~\eqref{eq:deficits}, so is the exponent \(1/2\) in~\eqref{eq:suff}.
\end{proposition}

\begin{proof}
\textit{Step~1: A lower bound for \(h(\Omega_\omega)\).}
Applying \(N-2\) times to \(h(\Omega_\omega)\) the lower bound \(h_k(K\times(0,a))\ge h_{k-1}(K)\), proved in Step~I of~\cite[Thm.~2.1]{PS25} for any open, bounded set \(K\) and any \(a>0\), we get \(h(\Omega_\omega)\ge h_2(T_\omega)\).
Now, the area, the perimeter, and the inradius of \(T_\omega\) are, respectively,
\[
|T_\omega|
=
\frac \omega2,
\qquad
P_\omega
\eqdef
1+\omega+\sqrt{1+\omega^2},
\qquad
\rho(T_\omega)
=
\frac{2|T_\omega|}{P_\omega}
=
\frac{\omega}{P_\omega}.
\]
Thus, by \cref{lem:triangle} and since \(\sqrt{1+\omega^2}=\omega+\frac1{2\omega}+O(\omega^{-3})\) as \(\omega\to+\infty\), we have
\begin{align}
h(\Omega_\omega)
&
\ge
h_2(T_\omega)
=
\frac{P_\omega}{\omega}+\sqrt{\frac{2\pi}{\omega}}
\nonumber
\\
&
=
2+\sqrt{\frac{2\pi}{\omega}}+\frac1\omega+O\big(\omega^{-2}\big)
\ge
2\left(1 +\sqrt{\frac{\pi}{2\omega}} \right),
\quad
\forall \omega\gg 1.
\label{eq:hT}
\end{align}

\medskip
\textit{Step~2: An upper bound for \(\lambda_{1,p}(\Omega_\omega)\).}
Let \(\bar p\eqdef\min\{p,2\}\) and \(\ell=\omega^{1/(\bar p+1)}\).
Since \(1-y/\omega>1-\ell/\omega\) for \(0<y<\ell\), and \(\ell<\omega\), the box
\[
Q_\omega=(0,1-\ell/\omega)\times(0,\ell)^{N-1}
\]
is contained in \(\Omega_\omega\).
By scaling, since \(\ell/\omega = \omega^{-\bar p/(\bar p+1)}\to0\), we have
\[
\lambda_{1,p}\big((0,1-\ell/\omega)\big)
=
\pi_p^p\big(1+O(\ell/\omega)\big),
\qquad
\text{and }
\lambda_{1,p}\big((0,\ell)^{N-1}\big)
=
O(\ell^{-p}).
\]
Our initial choice of \(\ell\) balances the two errors, as \(\ell/\omega=\ell^{-\bar p}=\omega^{-\bar p/(\bar p+1)}\).
If \(p\le2\), then \(\bar p=p\), and by the monotonicity of the eigenvalue and~\eqref{eq:products-le2}, we get
\[
\lambda_{1,p}(\Omega_\omega)
\le
\lambda_{1,p}(Q_\omega)
\le
\pi_p^p\big(1+O(\ell/\omega)\big)+O(\ell^{-p})
=
\pi_p^p\Big(1+O\big(\omega^{-\frac{p}{p+1}}\big)\Big).
\]
If otherwise \(p>2\), then \(\bar p=2\), and, since \(\lambda_{1,p}\big((0,\ell)^{N-1}\big)=\ell^{-p}\lambda_{1,p}\big((0,1)^{N-1}\big)\) and \(\ell^{-p}\le\ell^{-2}\), the last two terms in~\eqref{eq:products-ge2} are bounded by a constant, depending only on \(N\) and \(p\), times \(\ell^{-2}\), as \(\lambda_{1,p}\big((0,1-\ell/\omega)\big)\le2^p\pi_p^p\) for \(\omega\) large.
Hence, by the monotonicity of the eigenvalue and~\eqref{eq:products-ge2}, we get
\[
\lambda_{1,p}(\Omega_\omega)
\le
\lambda_{1,p}(Q_\omega)
\le
\pi_p^p\big(1+O(\ell/\omega)\big)+O(\ell^{-2})
=
\pi_p^p\Big(1+O\big(\omega^{-\frac23}\big)\Big).
\]
In both cases, we have
\begin{equation}
\label{eq:lamOm}
\lambda_{1,p}(\Omega_\omega)^{\frac1p}
\le
\pi_p\Big(1+O\big(\omega^{-\frac{\bar p}{\bar p+1}}\big)\Big),
\end{equation}
where the implicit constant depends only on \(N\) and \(p\).

\medskip
\textit{Step~3: Conclusion.}
Using~\eqref{eq:hT}--\eqref{eq:lamOm}, and expanding once again for \(\omega\gg 1\), we have
\[
\Fp[\Omega_\omega]
\le
\frac{\pi_p}{2}\cdot\frac{1+O\big(\omega^{-\frac{\bar p}{\bar p+1}}\big)}{1+\sqrt{\pi/(2\omega)}}
=
\frac{\pi_p}{2}\left(1-\sqrt{\frac{\pi}{2\omega}}+O\big(\omega^{-\frac{\bar p}{\bar p+1}}\big)\right).
\]
Since \(\bar p>1\), we have \(\frac{\bar p}{\bar p+1}>\frac12\), that is, \(\omega^{-\bar p/(\bar p+1)}=o(\omega^{-1/2})\).
Thus, there exists \(\omega_0=\omega_0(N,p)\) such that
\[
\Fp[\Omega_\omega]
\le
\frac{\pi_p}{2}\left(1-\frac12\sqrt{\frac{\pi}{\omega}}\right),
\qquad
\forall\, \omega\ge \omega_0.
\]
The claim follows using the upper bound in~\eqref{eq:wrelW}.
\end{proof}

\begin{remark}
\label{rem:planar-sharp}
In the plane,~\eqref{eq:suff} holds with the sharp constant \(\sqrt{\pi/2}\).
Indeed, every planar convex body satisfies \(h(\Omega)\le1/\rho(\Omega)+\sqrt{\pi/|\Omega|}\), see~\cite{Fto21} and~\cite[Eq.~(2)]{FMP24}.
Since \(\rho(\Omega)\le w^{(1)}(\Omega)/2\) by \cref{lem:rho-w}, and
\[
|\Omega|\ge\frac12\,w^{(1)}(\Omega)\diam(\Omega)\ge\frac12\,w^{(1)}(\Omega)\,w^{(2)}(\Omega),
\]
as \(\Omega\) contains two triangles with a common side of length \(\diam(\Omega)\) and total height at least \(w^{(1)}(\Omega)\), we get
\[
\rho(\Omega)\,h(\Omega)-1
\le
\rho(\Omega)\sqrt{\frac{\pi}{|\Omega|}}
\le
\sqrt{\frac{\pi}{2}}\,\sqrt{\wrel(\Omega)},
\qquad
\forall\,\Omega\in\BK^2.
\]
The constant is sharp, since \(\rho(T_\omega)h(T_\omega)-1=\rho(T_\omega)\sqrt{2\pi/\omega}\) by \cref{lem:triangle}, so that, by~\eqref{eq:w1TW} and the proof of \cref{lem:widthsW}, the ratio \(\big(\rho(T_\omega)h(T_\omega)-1\big)/\sqrt{\wrel(T_\omega)}\) converges to \(\sqrt{\pi/2}\) as \(\omega\to+\infty\).
\end{remark}

%%%%%%%%%%%%%%%%%%%%%%%%%
%%%%%%%%%%%%%%%%%%%%%%%%%
%%%%%%%%%%%%%%%%%%%%%%%%%
%%%%%%%%%%%%%%%%%%%%%%%%%

\section{Necessity}
\label{sec:qrc}
In this section, we prove the necessity in \cref{thm:A}.
For \(q=1\), the proof is quantitative, and it rests on a single geometric fact: the inner parallel sets of the Cheeger set of \(\Omega\) lose a fraction of perimeter of the order of \(\wrel(\Omega)\), see \cref{lem:decay}.
This gives the lower bound on \(\rho h-1\) directly, see \cref{prop:rho-h-lower}, and the one on \(\delta_{p,1}\) through P\'olya's argument~\cite{Pol60}, see \cref{thm:qrc}.
For \(q>1\), P\'olya's argument is not available, as it relies on the Cheeger set, and we argue by compactness, see \cref{sec:ratios}.

\subsection{Setting}
\label{sec:setting}
Here, \(N\ge2\), \(p\in(1,+\infty)\), and \(\Omega\in\BK^N\) are fixed.
We recall that \(\Omega\) admits a unique Cheeger set \(E\), which is moreover convex, see~\cite{AC09}.
Since \(E\) is also a Cheeger set of itself, we have \(h(E)=h(\Omega)\).
Denoting by \(d(x)=\dist(x,\partial E)\) the distance from the boundary, we let
\[
E^t\eqdef\{\,x\in E\,:\,d(x)>t\,\},
\qquad
L(t)\eqdef\H^{N-1}\big(\{\,d=t\,\}\big),
\qquad
\forall t\in [0, \rho(E)).
\]

We recall some classical facts.
The function \(d\) is \(1\)-Lipschitz, with \(|\nabla d|=1\) a.e. in \(E\) and \(\max d=\rho(E)\).
For \(0\le t<\rho(E)\), the inner parallel set \(E^t\) is a convex body, and its boundary is \(\{d=t\}\).
In particular, we have
\[
L(t)=\Per(E^t)
\qquad
\text{and}
\qquad
L(0)=\Per(E).
\]
Moreover, \(L\) is non-increasing, owing to the monotonicity of the perimeter with respect to inclusion of convex sets, see~\cite[Sect.~1.1]{SS24}.
Finally, by the coarea formula, see~\cite[Sect.~13.1]{Mag12book}, and since \(|\nabla d|=1\) a.e., for every Borel function \(g\ge0\) one has
\begin{equation}
\label{eq:coarea-d}
\int_Eg(d)\de x
=
\int_0^{\rho(E)} g(t)L(t)\de t,
\quad
\text{and in particular}
\quad
|E|
=
\int_0^{\rho(E)} L(t)\de t.
\end{equation}
We set
\begin{equation}
\label{eq:def-s}
s(t)
\eqdef
\int_0^tL(r)\de r,
\qquad
t\in[0,\rho(E)].
\end{equation}
Since \(0<L\le\Per(E)\) on \([0,\rho(E))\), by~\eqref{eq:coarea-d} the function \(s\) is a Lipschitz, increasing bijection of \([0,\rho(E)]\) onto \([0,|E|]\), and we denote by \(t(\sigma)\) its inverse.
We measure the decay of the perimeter of the inner parallel sets through the weights
\begin{equation}
\label{eq:vartheta}
\theta(t)
\eqdef
\frac{L(t)}{\Per(E)}\in(0,1],
\qquad
\vartheta(\sigma)
\eqdef
\theta\big(t(\sigma)\big),
\end{equation}
in the distance variable \(t\in[0,\rho(E))\) and in the volume variable \(\sigma\in[0,|E|)\), respectively; both are non-increasing, as \(L\) is.

Finally, we need a test function for the one-dimensional problem.
Let \(y_p\) be the positive first eigenfunction of the Dirichlet \(p\)-Laplacian on \((0,1)\), normalized by \(y_p(1/2)=1\).
We recall that \(y_p\) is symmetric about \(1/2\), it is strictly increasing on \((0,1/2)\), and
\[
(p-1)\,y_p'(x)^p+\pi_p^p\,y_p(x)^p
=
\pi_p^p,
\qquad
\forall\,x\in\Big(0,\frac12\Big),
\]
see~\cite[Sect.~2]{DP26}.
Therefore, one has
\[
0
<
y_p'(x)
\le
\frac{\pi_p}{(p-1)^{\sfrac1p}},
\qquad
\forall\,x\in\Big(0,\frac12\Big).
\]
We set
\begin{equation}
\label{eq:def-phi}
\varphi_p(r)
\eqdef
y_p\Big(\frac{r}2\Big),
\qquad
r\in[0,1],
\end{equation}
which is a Lipschitz, strictly increasing function with \(\varphi_p(0)=0\).
For the sake of notation, we also let
\begin{equation}
\label{eq:ap}
a_p
\eqdef
\frac{\|\varphi_p'\|^p_{L^p(1/2,1)}}{\|\varphi_p'\|^p_{L^p(0,1)}}
\in(0,1).
\end{equation}
Since \(\int_0^1|y_p'|^p\de x=\pi_p^p\int_0^1y_p^p\de x\), by symmetry and scaling one has
\begin{equation}
\label{eq:phip}
\int_0^1\varphi_p'(r)^p\de r
=
\Big(\frac{\pi_p}{2}\Big)^p\int_0^1\varphi_p(r)^p\de r.
\end{equation}

\subsection{Improved P\'olya's argument}
\label{sec:volume}
The following lemma is P\'olya's argument, written so as to keep track of the weight \(\vartheta\) introduced in~\eqref{eq:vartheta}, which the original argument simply bounds by \(1\).

\begin{lemma}
\label{lem:rayleigh}
Let \(N\ge2\), \(p\in(1,+\infty)\), and \(\Omega\in\BK^N\), let \(E\) be the Cheeger set of \(\Omega\), and let \(\vartheta\) be defined by~\eqref{eq:vartheta}.
Then, for every Lipschitz function \(\psi\colon[0,|E|]\to\R\) with \(\psi(0)=0\) and \(\psi\not\equiv0\), one has
\begin{equation}
\label{eq:rayleigh}
\Fp[\Omega]^p
\le
|E|^p\,\frac{\int_0^{|E|}|\psi'(\sigma)|^p\,\vartheta(\sigma)^p\de\sigma}{\int_0^{|E|}|\psi(\sigma)|^p\de\sigma}.
\end{equation}
\end{lemma}

\begin{proof}
We follow the proof of~\cite[Lem.~3.7]{CLS26}, keeping track of \(\vartheta\).
Let \(d(x)=\dist(x,\partial E)\) be the distance from the boundary of the Cheeger set \(E\), let \(L(t)=\H^{N-1}(\{d=t\})\) be the perimeter of the inner parallel set of \(E\) at distance \(t\), and let \(s\) be defined by~\eqref{eq:def-s}.
Since \(s\) and \(d\) are Lipschitz, the function \(u\eqdef\psi\circ s\circ d\) is Lipschitz on \(\overline E\) and it vanishes on \(\partial E\), hence \(u\in W^{1,p}_0(E)\).
By~\eqref{eq:def-s}, \(s\) is Lipschitz and strictly increasing on \([0,\rho(E)]\), with \(s'=L>0\) a.e., so that, for every negligible set \(Z\subset[0,|E|]\), the set \(s^{-1}(Z)\) is negligible, as \(\int_{s^{-1}(Z)}L\de t=|Z|=0\).
Applying this to the set where \(\psi\) is not differentiable, we get that \(\psi\circ s\) is Lipschitz on \([0,\rho(E)]\), with \((\psi\circ s)'=\psi'(s)\,L\) a.e.
Moreover, denoting by \(Z'\) the negligible set where \(\psi\circ s\) is not differentiable,~\eqref{eq:coarea-d} with \(g=\mathbf{1}_{Z'}\) gives \(|d^{-1}(Z')|\le\Per(E)\,|Z'|=0\), so that the chain rule applies a.e.; since \(|\nabla d|=1\) a.e., we get
\[
|\nabla u|
=
|\psi'(s(d))|\,L(d)
\qquad
\text{a.e.\ in }E.
\]
Hence, by~\eqref{eq:coarea-d} and the change of variables \(\sigma=s(t)\), \(\de\sigma=L(t)\de t\), we get
\[
\int_E|\nabla u|^p\de x
=
\int_0^{\rho(E)}|\psi'(s(t))|^pL(t)^{p+1}\de t
=
\Per(E)^p\!\int_0^{|E|}|\psi'(\sigma)|^p\vartheta(\sigma)^p\de\sigma,
\]
while
\[
\int_E|u|^p\de x
=
\int_0^{\rho(E)}|\psi(s(t))|^pL(t)\de t
=
\int_0^{|E|}|\psi(\sigma)|^p\de\sigma .
\]
Since \(\lambda_{1,p}(\Omega)\le\lambda_{1,p}(E)\) and \(h(\Omega)^p=\Per(E)^p/|E|^p\),~\eqref{eq:rayleigh} follows.
\end{proof}

\begin{lemma}
\label{lem:deficit}
Let \(N\), \(p\), \(\Omega\), \(E\), and \(\vartheta\) be as in \cref{lem:rayleigh}, and let \(a_p\) be defined by~\eqref{eq:ap}.
If there exists \(\zeta\in[0,1]\) such that \(\vartheta(\sigma)\le1-\zeta\) for a.e.\ \(\sigma\in[|E|/2,|E|)\), then
\[
\Fp[\Omega]^p
\le
\Big(\frac{\pi_p}{2}\Big)^p\big(1-a_p\,\zeta\big).
\]
\end{lemma}

\begin{proof}
Let \(\psi(\sigma)=\varphi_p(\sigma/|E|)\) in~\eqref{eq:rayleigh}, with \(\varphi_p\) as in~\eqref{eq:def-phi}.
By scaling and by~\eqref{eq:phip}, we have
\[
|E|^p\,\frac{\displaystyle\int_0^{|E|}|\psi'|^p\de\sigma}{\displaystyle\int_0^{|E|}|\psi|^p\de\sigma}
=
\frac{\displaystyle\int_0^1\varphi_p'^{\,p}\de r}{\displaystyle\int_0^1\varphi_p^p\de r}
=
\Big(\frac{\pi_p}{2}\Big)^p
\qquad
\text{and}
\qquad
\frac{\displaystyle\int_{|E|/2}^{|E|}|\psi'|^p\de\sigma}{\displaystyle\int_0^{|E|}|\psi'|^p\de\sigma}
=
a_p.
\]
As \(\vartheta\le1\) on \([0,|E|/2]\), while \(\vartheta \le 1-\zeta\) a.e. on \([|E|/2,|E|)\) and \((1-\zeta)^p\le1-\zeta\), we get
\[
\int_0^{|E|}|\psi'|^p\vartheta^p\de\sigma
\le
\int_0^{|E|}|\psi'|^p\de\sigma-\zeta\int_{|E|/2}^{|E|}|\psi'|^p\de\sigma
=
\big(1-a_p\,\zeta\big)\int_0^{|E|}|\psi'|^p\de\sigma.
\]
Since \(\psi\) is Lipschitz, with \(\psi(0)=0\) and \(\psi\not\equiv0\), we can apply~\eqref{eq:rayleigh}, and the claim follows.
\end{proof}

We notice that \cref{lem:deficit} with \(\zeta=0\) gives back the non-strict version of~\eqref{eq:reverse-p}.

\subsection{The quantitative inequality and the necessity}
\label{sec:quantitative}
We now estimate from above the weight \(\vartheta\), so as to apply the previous lemma; this amounts to a quantitative form of the strict perimeter-regularity of convex sets, see~\cite[Ex.~3.2]{CLS26}.
To this aim, we first bound \(\theta(t)\), by applying \cref{lem:w2-mono,lem:W1W2} to the inner parallel sets of the Cheeger set.

\begin{lemma}
\label{lem:decay}
Let \(N\ge2\) and \(\Omega\in\BK^N\), let \(E\) be the Cheeger set of \(\Omega\), and let \(\theta\) be defined by~\eqref{eq:vartheta}.
Then, one has
\[
\theta(t)
\le
1-\frac{(N-1)\,t}{2^{N-1}\sqrt2\,C_N\,w^{(2)}(\Omega)},
\qquad
\forall\,0\le t\le\frac{\rho(E)}2,
\]
with \(C_N\) as in \cref{lem:W1W2}.
\end{lemma}

\begin{proof}
Fix \(t\in(0,\rho(E)/2]\), the claim being trivial for \(t=0\).
Let \(E^t=\{\,x\in E\,:\,\dist(x,\partial E)>t\,\}\) be the inner parallel set of \(E\) at distance \(t\), so that \(\theta(t)=\Per(E^t)/\Per(E)\).
Since \(B_t(x)\subseteq E\) for every \(x\in E^t\), we have \(E^t+B_t\subseteq E\), and both sets are convex.
Moreover, since \(E^t+B_t=E^t+tB\) and \((E^t+tB)+rB=E^t+(t+r)B\) for \(r\ge0\), the perimeter of \(E^t+B_t\) is the derivative of \(r\mapsto|E^t+rB|\) at \(r=t\), as, for a convex body, the perimeter equals the derivative of the volume of its outer parallel sets.
Thus, by the Steiner formula~\eqref{eq:steiner}, we have
\begin{align*}
\Per(E^t +B_t)
&
=
\frac{\mathrm{d}}{\mathrm{d} r} |E^t+ rB|\Big|_{r=t}
\\
&
=
\frac{\mathrm{d}}{\mathrm{d} r} \sum_{j=0}^N \binom{N}{j}W_j(E^t)r^j \Big|_{r=t}
=
\sum_{j=1}^Nj\binom NjW_j(E^t)\,t^{j-1}.
\end{align*}
Hence, by the monotonicity of the perimeter, by the above formula, by the relation \(\Per(E^t)=N\,W_1(E^t)\), and dropping the nonnegative terms with \(j\ge3\), we get
\[
\Per(E)
\ge
\Per\big(E^t+B_t\big)
=
\sum_{j=1}^Nj\binom NjW_j(E^t)\,t^{j-1}
\ge
\Per(E^t)+N(N-1)\,W_2(E^t)\,t .
\]
By \cref{lem:W1W2,lem:w2-mono}, as \(E^t\subseteq E\subseteq\Omega\), we have
\[
W_2(E^t)
\ge
\frac{W_1(E^t)}{C_N\,w^{(2)}(E^t)}
\ge
\frac{W_1(E^t)}{\sqrt2\,C_N\,w^{(2)}(\Omega)}.
\]
Moreover, let \(z\) be the center of an inball of \(E\), so that \(B_{\rho(E)}(z)\subseteq E\), and let \(t'\in(t,\rho(E))\).
For every \(a\in E\), by the convexity of \(E\) and since \(B_{t'}=\frac{t'}{\rho(E)}\,B_{\rho(E)}\), we have
\[
z+\Big(1-\frac{t'}{\rho(E)}\Big)(a-z)+B_{t'}
=
\Big(1-\frac{t'}{\rho(E)}\Big)\,a+\frac{t'}{\rho(E)}\,B_{\rho(E)}(z)
\subseteq
E.
\]
Hence, every point of \(z+(1-t'/\rho(E))(E-z)\) has distance at least \(t'>t\) from \(\partial E\), that is,
\[
E^t
\supseteq
z+\Big(1-\frac{t'}{\rho(E)}\Big)(E-z),
\]
so that the monotonicity, the translation invariance, and the \((N-1)\)-homogeneity of \(W_1\) give
\[
W_1(E^t)
\ge
\Big(1-\frac{t'}{\rho(E)}\Big)^{N-1}W_1(E).
\]
Letting \(t'\to t^+\), recalling that \(t\le\rho(E)/2\), and owing once again to the relationship between perimeter and first quermassintegral \(\Per(E)=N\,W_1(E)\), we get
\[
W_1(E^t)
\ge
\frac{W_1(E)}{2^{N-1}}
=
\frac{\Per(E)}{N\,2^{N-1}}.
\]
Plugging the last two estimates into the first one, we obtain
\begin{align*}
\Per(E)-\Per(E^t)
&\ge
N(N-1)\,W_2(E^t)\,t
\ge
\frac{N(N-1)\,W_1(E^t)\,t}{\sqrt2\,C_N\,w^{(2)}(\Omega)}
\\
&\ge
\frac{(N-1)\,\Per(E)\,t}{2^{N-1}\sqrt2\,C_N\,w^{(2)}(\Omega)},
\end{align*}
which is the claim, as \(\theta(t)=\Per(E^t)/\Per(E)\).
\end{proof}

As a first consequence, the decay of the perimeter of the inner parallel sets of the Cheeger set yields a purely geometric quantitative lower bound on \(\rho h\).

\begin{proposition}[Lower bound on \(\rho h\)]
\label{prop:rho-h-lower}
Let \(N\ge2\).
For every \(\Omega\in\BK^N\), one has
\begin{equation}
\label{eq:rho-h-lower}
\rho(\Omega)\,h(\Omega)
\ge
1+\gamma_N\,\wrel(\Omega),
\qquad
\text{where }
\gamma_N
\eqdef
\frac{3(N-1)}{2^{N+3}\sqrt2\,N^2\,C_N},
\end{equation}
with \(C_N\) as in \cref{lem:W1W2}.
\end{proposition}

\begin{proof}
Let \(E\) be the Cheeger set of \(\Omega\), let \(L(t)=\Per(E^t)\) be the perimeter of the inner parallel set of \(E\) at distance \(t\), and set
\[
c
\eqdef
\frac{N-1}{2^{N-1}\sqrt2\,C_N\,w^{(2)}(\Omega)}.
\]
By \cref{lem:decay}, we have \(L(t)\le\Per(E)\,(1-c\,t)\) for \(0\le t\le\rho(E)/2\), and, as \(L\) is non-increasing, \(L(t)\le L(\rho(E)/2)\le\Per(E)\,(1-c\,\rho(E)/2)\) for \(\rho(E)/2\le t<\rho(E)\).
Hence, by~\eqref{eq:coarea-d},
\begin{align*}
|E|
=
\int_0^{\rho(E)}L(t)\de t
&
\le
\Per(E)\left(\int_0^{\frac{\rho(E)}2}(1-c\,t)\de t+\frac{\rho(E)}2\Big(1-\frac{c\,\rho(E)}2\Big)\right)
\\
&
=
\Per(E)\,\rho(E)\Big(1-\frac{3c\,\rho(E)}{8}\Big).
\end{align*}
In particular, \(3c\,\rho(E)/8<1\), as \(|E|>0\).
Since \(h(\Omega)=h(E)=\Per(E)/|E|\) and \(1/(1-x)\ge1+x\) for \(x\in[0,1)\), we get
\[
\rho(E)\,h(\Omega)
\ge
1+\frac{3c\,\rho(E)}{8}.
\]
Finally, \(\rho(\Omega)\ge\rho(E)\), and, by \cref{lem:slab} applied to \(E\) and to \(\Omega\), and by \cref{lem:rho-w}, we have
\[
\rho(E)
\ge
\frac{1}{h(E)}
=
\frac{1}{h(\Omega)}
\ge
\frac{\rho(\Omega)}{N}
\ge
\frac{w^{(1)}(\Omega)}{2N^2}.
\]
Combining these estimates, we obtain
\[
\rho(\Omega)\,h(\Omega)
\ge
\rho(E)\,h(\Omega)
\ge
1+\frac{3c\,w^{(1)}(\Omega)}{16N^2}
=
1+\gamma_N\,\wrel(\Omega).
\qedhere
\]
\end{proof}

We are now ready to prove the main result of this section.

\begin{theorem}[Quantitative reverse Cheeger inequality]
\label{thm:qrc}
Let \(N\ge2\) and let \(p\in(1,+\infty)\).
There exists a constant \(g_{N,p}>0\) such that, for any \(\Omega\in\BK^N\),
\begin{equation}
\label{eq:qrc-p}
\Fp[\Omega]
\le
\frac{\pi_p}{2}\Big(1-g_{N,p}\,\wrel(\Omega)\Big).
\end{equation}
\end{theorem}

\begin{remark}
\label{rem:g_kp}
For the sake of completeness, we remark that the constant \(g_{N,p}\) in the statement of \cref{thm:qrc} can be chosen as
\[
g_{N,p}
=
\frac{(N-1)\,a_p}{2^{N+1}\sqrt2\,p\,N^{2}\,C_N},
\]
with \(a_p\) as in~\eqref{eq:ap} and \(C_N\) as in \cref{lem:W1W2}.
For \(p=2\), one has \(\displaystyle a_2=\frac12-\frac1\pi\).
\end{remark}

\begin{proof}[Proof of \cref{thm:qrc}]
Let \(E\) be the Cheeger set of \(\Omega\), let \(L(t)=\Per(E^t)\) be the perimeter of the inner parallel set of \(E\) at distance \(t\), and let \(s\), \(\theta\), and \(\vartheta\) be defined by~\eqref{eq:def-s} and~\eqref{eq:vartheta}, with \(t(\sigma)\) the inverse of \(s\).
We aim at applying \cref{lem:deficit}, that is, we need to bound \(\vartheta\) away from \(1\) on the interval \([|E|/2,|E|]\).
We first show that this interval corresponds to distances \(t\ge1/(2h(\Omega))\) from \(\partial E\), and then we use \cref{lem:decay}.
Owing to the monotonicity of the perimeter of convex bodies with respect to inclusion, we have \(L(t)\le\Per(E)\), so that \(s(t)\le\Per(E)\,t\) by~\eqref{eq:def-s}.
Evaluating this inequality at \(t=t(\sigma)\), and recalling that \(s(t(\sigma))=\sigma\), we get \(\sigma\le\Per(E)\,t(\sigma)\), so that
\begin{equation}
\label{eq:ordering-ts}
t(\sigma)
\ge
\frac{\sigma}{\Per(E)}
\ge
\frac{|E|}{2\Per(E)}
=
\frac1{2h(\Omega)},
\qquad
\forall\,\sigma\in\big[|E|/2,|E|\big),
\end{equation}
where the last equality holds as \(h(\Omega)=h(E)=\Per(E)/|E|\).
As \(\theta\) is non-increasing, by~\eqref{eq:ordering-ts} we get
\[
\vartheta(\sigma)
=
\theta\big(t(\sigma)\big)
\le
\theta\Big(\frac1{2h(\Omega)}\Big).
\]
Since \(E\) is convex and \(h(E)=h(\Omega)\), \cref{lem:slab} applied to \(E\) gives \(\rho(E)\ge1/h(\Omega)\), so that \(t=1/(2h(\Omega))\le\rho(E)/2\) is admissible in \cref{lem:decay}.
Therefore, by \cref{lem:decay} with \(t=1/(2h(\Omega))\), we get
\[
\vartheta(\sigma)
\le
1-\frac{N-1}{2^N\sqrt2\,C_N\,w^{(2)}(\Omega)\,h(\Omega)},
\qquad
\forall\,\sigma\in[|E|/2,|E|).
\]
By~\eqref{eq:h-rho} and \cref{lem:rho-w}, we have
\[
h(\Omega)
\le
\frac{N}{\rho(\Omega)}
\le
\frac{2N^2}{w^{(1)}(\Omega)},
\]
so that, setting
\[
\zeta
\eqdef
\frac{N-1}{2^{N+1}\sqrt2\,N^2\,C_N}\,\frac{w^{(1)}(\Omega)}{w^{(2)}(\Omega)}
=
p\,g_{N,p}\,\frac{\wrel(\Omega)}{a_p},
\]
we have \(\vartheta\le1-\zeta\) on \([|E|/2,|E|)\).
In particular, \(\zeta<1\), as \(\vartheta>0\).
Hence, \cref{lem:deficit} applies with this \(\zeta\), and it gives
\[
0
<
\Fp[\Omega]^p
\le
\Big(\frac{\pi_p}{2}\Big)^p\Big(1-p\,g_{N,p}\,\wrel(\Omega)\Big).
\]
Hence the nonnegative number \(\xi\eqdef p\,g_{N,p}\,\wrel(\Omega)\) is smaller than \(1\), so that~\eqref{eq:qrc-p} follows from the trivial estimate \((1-\xi)^{1/p}\le1-\xi/p\), valid whenever \(\xi\in[0,1]\).
\end{proof}

\begin{remark}
\label{rem:two-proofs}
Up to the value of the constant, \cref{prop:rho-h-lower} also follows from \cref{thm:qrc} and~\eqref{eq:deficits}, as \(\rho h-1\ge\delta_{\infty,1}\ge\delta_{2,1}\ge g_{N,2}\,\wrel\); in particular,~\eqref{eq:B-lower} for \(p=\infty\) also holds with \(g_{N,\infty}=g_{N,2}\).
The proof of \cref{prop:rho-h-lower} given above, however, is purely geometric, and it does not involve eigenvalues.
\end{remark}

\begin{remark}[Dimension one]
\label{rem:k1}
For an interval, the Cheeger set is the interval itself, \(L\equiv2\), \(\theta\equiv1\), and~\eqref{eq:rayleigh} with \(\psi=\varphi_p(\cdot/|E|)\) is an equality, consistently with \(\Fp[I]=\pi_p/2\) and~\eqref{eq:J1}.
Accordingly, there is no gap in dimension one: the factor \(N-1\) in \(g_{N,p}\) comes from the second term in the Steiner formula, which is absent for intervals, as eroding an interval does not decrease its perimeter.
\end{remark}

\begin{remark}[Optimality of the linear rate]
\label{rem:order}
For the boxes \(\Sigma_\ell=(0,1)\times(0,\ell)^{N-1}\), with \(\ell>1\), one has \(\wrel(\Sigma_\ell)=1/\ell\), and testing~\eqref{eq:defh} with \(\Sigma_\ell\) itself gives
\[
h(\Sigma_\ell)
\le
\frac{\Per(\Sigma_\ell)}{|\Sigma_\ell|}
=
2+\frac{2(N-1)}{\ell}.
\]
Since \(\rho(\Sigma_\ell)=1/2\), we get
\[
\rho(\Sigma_\ell)\,h(\Sigma_\ell)
\le
1+(N-1)\,\wrel(\Sigma_\ell),
\]
so that, by~\eqref{eq:deficits},
\[
\delta_{p,1}[\Sigma_\ell]
\le
(N-1)\,\wrel(\Sigma_\ell),
\qquad
\forall\,p\in(1,+\infty).
\]
Thus,~\eqref{eq:qrc-p} is sharp up to the value of \(g_{N,p}\), for every \(p\in(1,+\infty)\), and~\eqref{eq:rho-h-lower} is sharp up to the value of \(\gamma_N\).
\end{remark}

\subsection{Necessity for ratios of eigenvalues}
\label{sec:ratios}
We now show that a vanishing relative width is also necessary for maximizing \(F_{p,q}[\,\cdot\,]\) when \(q>1\).
Unlike for \(q=1\), we argue by compactness, which gives no rate, slicing convex bodies along some of their principal directions.
For \(1\le k<N\), we write \(\R^N=\R^k\times\R^{N-k}\), with points \((x,z)\), we let \(Z\eqdef\{0\}\times\R^{N-k}\), which we identify with \(\R^{N-k}\), and, for \(\Omega\in\BK^N\) and \(z\in\pi_Z(\Omega)\), we denote by
\[
S_z(\Omega)
\eqdef
\{x\in\R^k:(x,z)\in\Omega\}
\in
\BK^k
\]
the section of \(\Omega\) over \(z\).
We use \(\Lambda_r\) as in~\eqref{eq:Lambdar}, for convex bodies of any dimension, so that \(F_{p,q}=(\pi_p \Lambda_p)/(\pi_q\Lambda_q)\), see~\eqref{eq:rewriting-F-Lambda} and the discussion following it.
The following lemma extends to \(k\)-dimensional sections, for every \(1\le k<N\), the two estimates in~\cite[Lem.~3.3 and Prop.~3.5]{BBP23}, which concern the \((N-1)\)-dimensional sections orthogonal to a diameter.
Compared with~\cite{BBP23}, in point~\ref{item:sections-upper} we also need a lower bound on the inradius of the sections, which holds in our application, see \cref{thm:ratios}.

\begin{lemma}
\label{lem:sections}
Let \(1\le k<N\).
Then, the following hold.
\begin{enumerate}[label=(\roman*)]
\item
\label{item:sections-lower}
For every \(\Omega\in\BK^N\) and \(r\in(1,+\infty)\), one has
\[
\Lambda_r(\Omega)\ge\inf\big\{\Lambda_r(S_z(\Omega)):z\in\pi_Z(\Omega)\big\}.
\]
\item
\label{item:sections-upper}
Let \((\Omega_n)_n\subset\BK^N\) be such that \(\diam\big(\pi_{Z^\perp}(\Omega_n)\big)\le d\) for some \(d>0\), and let \(z_n\in\pi_Z(\Omega_n)\) and \(t_n\to+\infty\) be such that
\[
\overline{B_{t_n}(z_n)}\subset\pi_Z(\Omega_n)
\qquad
\text{and }
\quad
\rho\big(S_{z_n}(\Omega_n)\big)\ge\varrho_0,
\]
for some \(\varrho_0>0\).
Then, as \(n\to+\infty\),
\begin{equation}
\label{eq:sections-upper}
\Lambda_r(\Omega_n)
\le
\big(1+o(1)\big)\,\Lambda_r\big(S_{z_n}(\Omega_n)\big),
\qquad
\forall\,r\in(1,+\infty].
\end{equation}
\end{enumerate}
\end{lemma}

\begin{proof}
As for~\ref{item:sections-lower}, as \(\Lambda_r=\lambda_{1,r}^{\sfrac1r}/\pi_r\) by~\eqref{eq:Lambdar}, it is enough to prove the claim for \(\lambda_{1,r}\).
Let \(\mu\) be the infimum of \(\lambda_{1,r}(S_z(\Omega))\) over \(z\in\pi_Z(\Omega)\), and let \(u\in C^\infty_c(\Omega)\).
For every \(z\in\pi_Z(\Omega)\), the function \(u(\,\cdot\,,z)\) belongs to \(C^\infty_c(S_z(\Omega))\), so that, since \(|\nabla u|\ge|\nabla_xu|\),
\[
\int_\Omega|\nabla u|^r\de x\de z
\ge
\int_{\pi_Z(\Omega)}\int_{S_z(\Omega)}|\nabla_xu|^r\de x\de z
\ge
\mu\int_\Omega|u|^r\de x\de z,
\]
and~\ref{item:sections-lower} follows by the density of \(C^\infty_c(\Omega)\) in \(W^{1,r}_0(\Omega)\).

As for~\ref{item:sections-upper}, we fix \(n\), and we drop the index \(n\), writing \(\Omega\), \(z_0\), and \(t\) in place of \(\Omega_n\), \(z_n\), and \(t_n\).
Up to a translation in \(\R^k\), we may assume that \(B_{\varrho_0}\subseteq S_{z_0}(\Omega)\).
We now let \(d_\perp\eqdef\diam\big(\pi_{Z^\perp}(\Omega)\big)\le d\), and we set
\begin{equation}
\label{eq:def-eps}
s\eqdef\Big(1+\frac d{\varrho_0}\Big)\frac1{\sqrt t},
\qquad
\mathcal C\eqdef(1-s)\,S_{z_0}(\Omega)\times B_{\sqrt t}(z_0).
\end{equation}
As \(t\to+\infty\), we may assume that \(n\) is so large that \(s<1\) and that \(\sqrt t\ge d\).

We claim that \(\mathcal C\subseteq\Omega\), that is, for every \(z\in B_{\sqrt t}(z_0)\) the section of \(\mathcal C\) over \(z\), which is \((1-s)S_{z_0}(\Omega)\) independently of \(z\), is contained in \(S_z(\Omega)\).
For \(z=z_0\), this holds, since \(S_{z_0}(\Omega)\) is convex and contains \(0\).
Let then
\begin{equation}
\label{eq:def-tau}
z\in B_{\sqrt t}(z_0)\setminus\{z_0\},
\qquad
\tau\eqdef\frac{|z-z_0|}{t}<\frac{1}{\sqrt t},
\qquad
\text{and }
z'\eqdef z_0+\frac{z-z_0}{\tau},
\end{equation}
so that \(z=(1-\tau)z_0+\tau z'\).
As \(|z'-z_0|=t\), we have \(z'\in\pi_Z(\Omega)\), and we pick \(x'\in S_{z'}(\Omega)\); as \(x'\) and \(0\) belong to \(\pi_{Z^\perp}(\Omega)\), we have \(|x'|\le d_\perp\).
By the convexity of \(\Omega\), we have
\begin{equation}
\label{eq:gattopanz}
(1-\tau)\,S_{z_0}(\Omega)+\tau x'\subseteq S_z(\Omega).
\end{equation}
As \(S_{z_0}(\Omega)\) is convex and contains \(B_{\varrho_0}\subset\R^k\), and \(s>\tau\) by~\eqref{eq:def-eps}--\eqref{eq:def-tau}, we have
\begin{equation}
\label{eq:croccopanz}
(1-s)\,S_{z_0}(\Omega)+(s-\tau)\,B_{\varrho_0}
\subseteq
(1-s)\,S_{z_0}(\Omega)+(s-\tau)\,S_{z_0}(\Omega)
=
(1-\tau)\,S_{z_0}(\Omega).
\end{equation}
Further, since \(|x'|\le d_\perp \le d\), by~\eqref{eq:def-eps}--\eqref{eq:def-tau}, we also have
\[
|\tau x'|
\le
\frac{d_\perp}{\sqrt t}
\le
\frac{d}{\sqrt t}
<
(s-\tau)\varrho_0,
\]
that is, \(-\tau x'\in(s-\tau)B_{\varrho_0}\).
Therefore, owing to~\eqref{eq:croccopanz} first and then to~\eqref{eq:gattopanz}, we have
\[
(1-s)\,S_{z_0}(\Omega)
=
(1-s)\,S_{z_0}(\Omega)-\tau x'+\tau x'
\subseteq
(1-\tau)\,S_{z_0}(\Omega)+\tau x'
\subseteq
S_z(\Omega),
\]
which proves the claim.

For \(r=+\infty\), let \(x_0\) be the center of an inball of the base \((1-s)S_{z_0}(\Omega)\) of \(\mathcal C\), whose radius is \((1-s)\rho\big(S_{z_0}(\Omega)\big)\).
As \(S_{z_0}(\Omega)\subseteq\pi_{Z^\perp}(\Omega)\) and \(\sqrt t\ge d\), we have
\[
(1-s)\,\rho\big(S_{z_0}(\Omega)\big)
\le
\frac{d_\perp}{2}
\le
\frac d2
<
\sqrt t.
\]
Hence, the ball of radius \((1-s)\rho\big(S_{z_0}(\Omega)\big)\) centered at \((x_0,z_0)\) is contained in \(\mathcal C\subseteq\Omega\), as its projections onto \(\R^k\) and onto \(Z\) are contained in the base of \(\mathcal C\) and in \(B_{\sqrt t}(z_0)\), respectively.
Therefore, \(\rho(\Omega)\ge(1-s)\rho\big(S_{z_0}(\Omega)\big)\), which is~\eqref{eq:sections-upper}, as \(\Lambda_\infty=1/(2\rho)\) by~\eqref{eq:Lambdar} and the conventions of \cref{sec:intro}.

For \(r\in(1,+\infty)\), we let \(B_1\) be the unit ball of \(\R^{N-k}\), and
\[
\chi
\eqdef
\frac{\lambda_{1,r}\big(B_{\sqrt t}(z_0)\big)}{\lambda_{1,r}\big(S_{z_0}(\Omega)\big)}
=
\frac{\lambda_{1,r}(B_1)}{t^{r/2}\,\lambda_{1,r}\big(S_{z_0}(\Omega)\big)}.
\]
As \(2\rho\big(S_{z_0}(\Omega)\big)\le d_\perp\le d\), by~\eqref{eq:hersch-p} in dimension \(k\) we have \(\lambda_{1,r}\big(S_{z_0}(\Omega)\big)\ge(\pi_r/d)^r\), so that
\[
\chi
\le
\left(\frac{d}{\pi_r}\right)^r\,\frac{\lambda_{1,r}(B_1)}{t^{r/2}}\to0,
\qquad
n\to+\infty \quad (\text{i.e., } t\to +\infty).
\]
The two factors of \(\mathcal C\) have first eigenvalues \((1-s)^{-r}\lambda_{1,r}\big(S_{z_0}(\Omega)\big)\) and \(\lambda_{1,r}\big(B_{\sqrt t}(z_0)\big)\), the second over the first being at most \(\chi\).
Hence, by the monotonicity of the eigenvalue and by \cref{lem:products} applied with \(E=(1-s)S_{z_0}(\Omega)\) and \(F=B_{\sqrt t}(z_0)\), both for \(r\le2\) and for \(r>2\), we get
\[
\lambda_{1,r}(\Omega)
\le
\lambda_{1,r}(\mathcal C)
\le
\frac{\lambda_{1,r}\big(S_{z_0}(\Omega)\big)}{(1-s)^r}\,\Big(1+\chi+C_r\big(\chi^{2/r}+\chi\big)\Big),
\]
with \(C_r\) as in \cref{lem:products}.
As \(s,\chi\to0\), taking the \(r\)-th root gives~\eqref{eq:sections-upper}.
\end{proof}

\begin{theorem}[Necessity for ratios]
\label{thm:ratios}
Let \(N\ge2\) and \(1<q<p\le+\infty\).
If \((\Omega_n)_n\subset\BK^N\) satisfies \(F_{p,q}[\Omega_n]\to\pi_p/\pi_q\), then \(\wrel(\Omega_n)\to0\).
\end{theorem}

\begin{proof}
We use two facts.
First, by~\eqref{eq:rewriting-F-Lambda}--\eqref{eq:DP-strict}, we have \(\Lambda_p(K)<\Lambda_q(K)\) for every \(k\ge2\) and \(K\in\BK^k\), which, as \(q>1\), rests on~\cite[Thm.~1.1]{DP26}, see the discussion following~\eqref{eq:DP-strict}.
Second, if \(K,K_n\in\BK^k\) and \(\overline{K_n}\to\overline K\) in the Hausdorff distance, then
\begin{equation}
\label{eq:Lambda-cont}
\lim_{n\to+\infty}\Lambda_r(K_n)
=
\Lambda_r(K),
\qquad
\forall\,r\in(1,+\infty],
\end{equation}
by the well-known continuity of the first eigenvalue with respect to the Hausdorff distance on convex bodies, see~\cite{BB05book,HP18book} and the proof of~\cite[Lem.~3.3]{BBP23}, while for \(r=+\infty\) this is the continuity of the inradius.

Let now \((\Omega_n)_n\) be as in the statement, so that \(\Lambda_p(\Omega_n)/\Lambda_q(\Omega_n)\to1\) by~\eqref{eq:rewriting-F-Lambda}, and assume by contradiction that, up to a subsequence, \(\wrel(\Omega_n)\ge w_0\) for some \(w_0>0\).
By \cref{lem:widths}\ref{item:widths-box} and~\ref{item:widths-scaling}, and by the invariance of \(\Lambda_p/\Lambda_q\) and of \(\wrel\) under rigid motions and dilations, we may assume that \(w^{(1)}(\Omega_n)=1\), and that \(\Omega_n\subset\prod_{i=1}^N\big(0,w^{(i)}(\Omega_n)\big)\), with principal directions \(e_1,\dots,e_N\).
Up to a further subsequence, \(w^{(i)}(\Omega_n)\) converges in \([1,+\infty]\) for every \(i\).
Since \(w^{(2)}(\Omega_n)=1/\wrel(\Omega_n)\le1/w_0\), the largest index \(k\) such that \(w^{(k)}(\Omega_n)\) has a finite limit satisfies \(k\ge2\).
We let \(\bar w\eqdef\sup_nw^{(k)}(\Omega_n)<\infty\).
Moreover, \(\rho(\Omega_n)\ge1/(2N)\) by \cref{lem:rho-w}.

\medskip
\textit{Step~1: Reduction to \(k\)-dimensional convex bodies.}
We claim that there exist \(K_n\in\BK^k\), contained in \((0,\bar w)^k\), and \(\varrho_0>0\) such that \(\rho(K_n)\ge\varrho_0\) and, as \(n\to+\infty\),
\begin{equation}
\label{eq:Lambda-reduction}
\Lambda_q(\Omega_n)
\ge
\big(1-o(1)\big)\,\Lambda_q(K_n),
\qquad
\Lambda_p(\Omega_n)
\le
\big(1+o(1)\big)\,\Lambda_p(K_n).
\end{equation}
If \(k=N\), it is enough to take \(K_n\eqdef\Omega_n\) and \(\varrho_0\eqdef1/(2N)\).
Let then \(k<N\), so that \(Z=\vspan\langle e_1,\dots,e_k\rangle^\perp\).
By \cref{lem:proj} with \(j=k\), there exists a point \((\bar x_n, \bar z_n)\in \Omega_n\) such that the set \(\pi_Z(\Omega_n)\) contains the ball \(B_{\varrho_n}(\bar z_n)\), with
\begin{equation}
\label{eq:rho-explodes}
\varrho_n\eqdef \frac{w^{(k+1)}(\Omega_n)}{2(N-k)}\to+\infty,
\end{equation}
by our choice of \(k\).
Moreover, \(\pi_{Z^\perp}(\Omega_n)\subseteq(0,\bar w)^k\), so that every section of \(\Omega_n\) is contained in \((0,\bar w)^k\), and \(\diam(\pi_{Z^\perp}(\Omega_n))\le\sqrt k\,\bar w\).

The section through the center of an inball of \(\Omega_n\) contains a \(k\)-dimensional ball of radius \(1/(2N)\), so that
\begin{equation}
\label{eq:def-mun}
\mu_n
\eqdef
\inf\left\{ \lambda_{1,q}(S_z(\Omega_n))\,:\, z\in \pi_Z(\Omega_n)\right\}
\le
(2N)^q\lambda_{1,q}(B_1),
\end{equation}
with \(B_1\subset\R^k\) the unit ball.
Let \(s_n\eqdef\varrho_n^{-1/2}\), which, by~\eqref{eq:rho-explodes}, is smaller than \(1/2\) for \(n\) sufficiently large, let \(z_n^*\in\pi_Z(\Omega_n)\) be such that \(\lambda_{1,q}(S_{z_n^*}(\Omega_n))\le(1+s_n)\mu_n\), and let
\[
z_n
\eqdef
(1-s_n)z_n^*+s_n\bar z_n,
\qquad
K_n
\eqdef
S_{z_n}(\Omega_n).
\]
By the convexity of \(\pi_Z(\Omega_n)\), as \(z_n^*\in\pi_Z(\Omega_n)\) and \(B_{\varrho_n}(\bar z_n)\subseteq\pi_Z(\Omega_n)\), and by the choice of \(s_n\), we have
\[
B_{\sqrt{\varrho_n}}(z_n)
=
B_{s_n\varrho_n}(z_n)
=
(1-s_n)\,z_n^*+s_n\,B_{\varrho_n}(\bar z_n)
\subseteq
\pi_Z(\Omega_n).
\]
Moreover, for every \(x\in S_{z_n^*}(\Omega_n)\), the convexity of \(\Omega_n\) gives
\[
(1-s_n)(x,z_n^*)+s_n(\bar x_n,\bar z_n)=\big((1-s_n)x+s_n\bar x_n,\,z_n\big)\in\Omega_n,
\]
so that \(K_n\) contains the translate \((1-s_n)S_{z_n^*}(\Omega_n)+s_n\bar x_n\).
Thus, by \cref{lem:sections}\ref{item:sections-lower}, by the choice of \(z^*_n\), by scaling, and by monotonicity,
\begin{align*}
\lambda_{1,q}(\Omega_n)
\ge
\mu_n
\ge
\frac{\lambda_{1,q}(S_{z_n^*}(\Omega_n))}{1+s_n}
&
\ge
\frac{(1-s_n)^q}{1+s_n}\,\lambda_{1,q}((1-s_n)S_{z_n^*}(\Omega_n))
\\
&
\ge
\frac{(1-s_n)^q}{1+s_n}\,\lambda_{1,q}(K_n),
\end{align*}
which is the first inequality in~\eqref{eq:Lambda-reduction}.
In particular, as \(s_n\le 1/2\), we have, owing also to~\eqref{eq:def-mun}, \(\lambda_{1,q}(K_n)\le2 (4N)^q\lambda_{1,q}(B_1)\), so that~\eqref{eq:hersch-p} in dimension \(k\) gives
\[
\rho(K_n)
\ge
\varrho_0
\eqdef
\frac{\pi_q}{8N}\frac{1}{(2 \lambda_{1,q}(B_1))^{1/q}}.
\]

Conversely, as \(\overline{B_{t_n}(z_n)}\subset\pi_Z(\Omega_n)\) with \(t_n\eqdef s_n\varrho_n/2=\sqrt{\varrho_n}/2\to+\infty\), and as \(\rho(K_n)\ge\varrho_0\), \cref{lem:sections}\ref{item:sections-upper} with \(d\eqdef\sqrt k\,\bar w\) and \(r=p\) gives the second inequality in~\eqref{eq:Lambda-reduction}.

\medskip
\textit{Step~2: Conclusion.}
By the Blaschke Selection Theorem~\cite[Thm.~1.8.7]{Sch14book}, up to a subsequence, the closures of \(K_n\) converge in the Hausdorff distance to a compact convex set \(C\subseteq[0,\bar w]^k\).
Let \(B_{\varrho_0}(y_n)\subseteq K_n\), with \(y_n\to y\) up to a subsequence.
The limit ball \(B_{\varrho_0}(y)\) is contained in \(C\), so that the interior \(K\) of \(C\) belongs to \(\BK^k\).
By~\eqref{eq:Lambda-reduction} and by~\eqref{eq:Lambda-cont}, we have
\[
1
=
\lim_{n\to+\infty}\frac{\Lambda_p(\Omega_n)}{\Lambda_q(\Omega_n)}
\le
\liminf_{n\to+\infty}\frac{\Lambda_p(K_n)}{\Lambda_q(K_n)}
=
\frac{\Lambda_p(K)}{\Lambda_q(K)},
\]
which contradicts \(\Lambda_p(K)<\Lambda_q(K)\), see~\eqref{eq:rewriting-F-Lambda}--\eqref{eq:DP-strict}, as \(k\ge2\).
\end{proof}

\begin{remark}
\label{rem:compactness-q1}
The same compactness argument also gives a non-quantitative proof of the necessity for \(q=1\), as \cref{lem:sections}\ref{item:sections-lower} also holds for the Cheeger constant: by slicing, for every set \(E\subseteq\Omega\) of finite perimeter, \(\Per(E)\) is at least the integral over \(z\in\pi_Z(\Omega)\) of the perimeters of the sections of \(E\), see~\cite{AFP00book}.
\end{remark}

%%%%%%%%%%%%%%%%%%%%%%%%%
%%%%%%%%%%%%%%%%%%%%%%%%%
%%%%%%%%%%%%%%%%%%%%%%%%%
%%%%%%%%%%%%%%%%%%%%%%%%%

\section{Comparability of the deficits}
\label{sec:reverse-estimate}
In this section, we show that, for \(q=1\), the inequalities in~\eqref{eq:deficits} can be reversed, up to a multiplicative constant, so that the deficit in each reverse Cheeger inequality~\eqref{eq:reverse-p} is comparable to the purely geometric deficit \(\delta_{\infty,1}=1-1/(\rho h)\), and asymptotically equal to it.
The key step is an upper bound on \(\lambda_{1,p}\), which reverses the Hersch--Protter inequality~\eqref{eq:hersch-p} up to higher order terms in \(\rho h-1\), see \cref{prop:reverse-HP} below.
For \(p\in(1,+\infty)\), we set
\begin{equation}
\label{eq:eta}
\eta_p
\eqdef
\frac{2\bar p}{\bar p+1}
\in
\Big(1,\frac43\Big],
\qquad
\text{where }
\bar p
\eqdef
\min\{p,2\},
\end{equation}
and, for \(\Omega\in\BK^N\), we let
\begin{equation}
\label{eq:defs-alpha-beta}
\alpha
\eqdef
\frac{2\rho(\Omega)}{\pi_p}\,\lambda_{1,p}(\Omega)^{\frac1p}-1,
\qquad
\beta
\eqdef
\rho(\Omega)\,h(\Omega)-1,
\end{equation}
which measure how far \(\Omega\) is from equality in the Hersch--Protter inequality~\eqref{eq:hersch-p} and in \(\rho h>1\), respectively.
By~\eqref{eq:hersch-p} and since \((1+\alpha)/(1+\beta)=\frac{2}{\pi_p}\Fp[\Omega]<1\) by~\eqref{eq:reverse-p}, we have
\[
0\le\alpha<\beta.
\]

\begin{proposition}[Reverse Hersch--Protter inequality]
\label{prop:reverse-HP}
Let \(N\ge2\) and \(p\in(1,+\infty)\), and let \(\eta_p\) be defined by~\eqref{eq:eta}.
There exists a constant \(m_{N,p}>0\) such that, for every \(\Omega\in\BK^N\), one has
\begin{equation}
\label{eq:HP-excess}
0
\le
\frac{2\rho(\Omega)}{\pi_p}\,\lambda_{1,p}(\Omega)^{\frac1p}-1
\le
m_{N,p}\big(\rho(\Omega)h(\Omega)-1\big)^{\eta_p}.
\end{equation}
In particular,~\eqref{eq:HP-intro} holds with \(C_{N,p}'\eqdef N^{4/3}m_{N,p}\), and, for every \(\Omega\in\BK^N\),
\begin{equation}
\label{eq:expansion}
\delta_{\infty,1}[\Omega]-\delta_{p,1}[\Omega]
\le
C'_{N,p}\,\delta_{\infty,1}[\Omega]^{\eta_p}.
\end{equation}
\end{proposition}

\begin{proof}
Throughout the proof, \(N\), \(p\), and \(\Omega\) are fixed, and \(\alpha\) and \(\beta\) are as in~\eqref{eq:defs-alpha-beta}, so that~\eqref{eq:HP-excess} reads as \(0\le\alpha\le m_{N,p}\,\beta^{\eta_p}\), and its lower bound holds.
We start proving the upper bound in~\eqref{eq:HP-excess}, see Steps~1--5, under the extra assumption \(\beta\le a^{-3/2}\), where, with \(\gamma_N\) as in~\eqref{eq:rho-h-lower},
\begin{equation}
\label{eq:def-a}
a
\eqdef
\frac{64(N-1)^2}{\gamma_N}.
\end{equation}
As \(\gamma_N<1\) by its explicit expression in~\eqref{eq:rho-h-lower}, we have \(a\ge64(N-1)/\gamma_N \ge 64\).
Hence, since \(\bar p \le 2\), so that \(\frac{2}{\bar p+1}\ge\frac23\), the assumption \(\beta\le a^{-3/2}\le 1\) implies
\begin{equation}
\label{eq:beta0}
a\beta\le\frac18
\qquad
\text{and}
\qquad
\beta^{\frac{2}{\bar p+1}}\le\frac1a.
\end{equation}
All the quantities involved are invariant under rigid motions and dilations, so that we may assume \(w^{(1)}(\Omega)=1\), whence \(w^{(2)}(\Omega)=1/\wrel(\Omega)\).
We use the notation of \cref{lem:fibers}, and, up to a translation along \(X\), we have \(\Omega\subset(0,1)\times Y\) by \cref{lem:fibers}\ref{item:fibers-concave}.
Finally, we write \(\rho\eqdef\rho(\Omega)\), so that \(2\rho\le 1\) by \cref{lem:rho-w}.

\medskip
\textit{Step~1: Bounds on the inradius and on the Cheeger constant.}
We first claim that
\begin{equation}
\label{eq:rho-linear}
\rho
\ge
\frac12-(N-1)\,\wrel(\Omega).
\end{equation}
Let \(s\eqdef(N-1)\wrel(\Omega)\), and assume \(s<\frac12\), as otherwise there is nothing to prove.
By \cref{lem:full-fibers}, see specifically~\eqref{eq:cyl-in}, the body \(\Omega\) contains the cylinder \((s,1-s)\times B_{s\rho_Y}(y_s)\), with \(\rho_Y=\rho(\pi_Y(\Omega))\) and \(y_s\) as in the lemma.
By~\eqref{eq:rho}, and as \(\wrel(\Omega)\,w^{(2)}(\Omega)=w^{(1)}(\Omega)=1\), we have
\[
s\,\rho_Y
\ge
(N-1)\,\wrel(\Omega)\,\frac{w^{(2)}(\Omega)}{2(N-1)}
=
\frac12.
\]
Therefore, \(\Omega\) contains the cylinder \((s,1-s)\times B_{1/2}(y_s)\), hence a ball of radius \(\frac12-s\), and~\eqref{eq:rho-linear} follows.

By \cref{prop:rho-h-lower}, we have \(\wrel(\Omega)\le\beta/\gamma_N\), so that, as \(64(N-1)/\gamma_N\le a\), by~\eqref{eq:rho-linear} and~\eqref{eq:beta0} we get
\begin{equation}
\label{eq:rho-quarter}
\rho
\ge
\frac12-\frac{(N-1)\beta}{\gamma_N}
\ge
\frac12-\frac{a\beta}{64}
\ge
\frac14.
\end{equation}
Since \(h(\Omega)=(1+\beta)/\rho\), by the first two inequalities in~\eqref{eq:rho-quarter}, which give \(\rho\ge(1-a\beta/32)/2\), and by \((1-x)^{-1}\le1+2x\) for \(x\in[0,\frac12]\), we get
\begin{equation}
\label{eq:h-linear}
h(\Omega)
\le
\frac{2(1+\beta)}{1-a\beta/32}
\le
2(1+\beta)\Big(1+\frac{a\beta}{16}\Big)
=
2+2\beta+\frac{a\beta}{8}+\frac{a\beta^2}{8}
\le
2+a\beta,
\end{equation}
where in the last inequality we used \(2\beta\le a\beta/32\), as \(a\ge64\), and \(\beta^2\le\beta\le 1\).

\medskip
\textit{Step~2: The projection of the Cheeger set has large minimal width.}
Let \(E\) be the Cheeger set of \(\Omega\), which is convex, see~\cite{AC09}, and let \(P\eqdef\pi_Y(E)\in\BK^{N-1}\).
We claim that
\begin{equation}
\label{eq:wP}
w^{(1)}(P)
\ge
\frac{\gamma_N}{4\beta}.
\end{equation}
By~\eqref{eq:slab} applied to \(E\), since \(h(E)=h(\Omega)\), and by~\eqref{eq:h-linear} and~\eqref{eq:beta0}, we have
\[
w^{(1)}(E)
\ge
\frac{2}{h(\Omega)}
\ge
\frac{2}{2+a\beta}
\ge
\frac12.
\]
Moreover, as \(E\subseteq\Omega\), we have \(\rho(E)\le\rho\), so that \(\rho(E)h(E)\le\rho\,h(\Omega)=1+\beta\), and \cref{prop:rho-h-lower} applied to \(E\), together with the above lower bound on \(w^{(1)}(E)\), gives
\[
w^{(2)}(E)
\ge
\frac{\gamma_N\,w^{(1)}(E)}{\beta}
\ge
\frac{\gamma_N}{2\beta}.
\]
Let now \(u\in Y\) be a unit vector.
The plane spanned by \(e_1\) and \(u\) contains a unit vector \(v=\xi_1e_1+\xi_2u\), with \(\xi_1^2+\xi_2^2=1\), which is orthogonal to a first principal direction of \(E\).
By \cref{lem:widths}\ref{item:widths-slices} applied to \(E\), by the subadditivity of the support function as in the proof of \cref{lem:w2-mono}, and since \(w_{e_1}(E)\le w_{e_1}(\Omega)=1\), we get
\[
\frac{\gamma_N}{2\beta}
\le
w^{(2)}(E)
\le
w_v(E)
\le
|\xi_1|\,w_{e_1}(E)+|\xi_2|\,w_u(E)
\le
1+w_u(E).
\]
By the definition~\eqref{eq:def-a} of \(a\), and by~\eqref{eq:beta0}, we have \(\gamma_N/(4\beta)=16(N-1)^2/(a\beta)\ge1\), so that
\[
w_u(E)
\ge
\frac{\gamma_N}{2\beta}-1
\ge
\frac{\gamma_N}{4\beta}.
\]
Since \(w_u(P)=w_u(E)\) by~\eqref{eq:widths-slices}, and \(u\) is arbitrary,~\eqref{eq:wP} follows.

\medskip
\textit{Step~3: The Cheeger set contains a large cylinder.}
For \(y\in P\), let \(\tau_E(y)\) be the length of the fiber \(\{x\in X:(x,y)\in E\}\).
As in \cref{lem:fibers}, the function \(\tau_E\) is concave on \(P\), and \(\tau_E\le1\), as \(E\subseteq\Omega\subset(0,1)\times Y\).
The graphs of the upper and of the lower endpoints of these fibers are disjoint subsets of \(\partial E\).
Each of them is mapped onto \(P\) by the \(1\)-Lipschitz map \(\pi_Y\), so that \(\Per(E)=\H^{N-1}(\partial E)\ge2|P|\).
Since \(|E|=\int_P\tau_E\de y\) and \(h(\Omega)=h(E)=\Per(E)/|E|\), by~\eqref{eq:h-linear} we get
\begin{align}
\frac{1}{|P|}\int_P(1-\tau_E)\de y
&
=
1-\frac{|E|}{|P|}
\le
1-\frac{2|E|}{\Per(E)}
\nonumber
\\
&
=
1-\frac{2}{h(\Omega)}
\le
1-\frac{2}{2+a\beta}
=
\frac{a\beta}{2+a\beta}
\le
\frac{a\beta}{2}.
\label{eq:fibers-mean}
\end{align}
Let \(Q\eqdef\{\,y\in P:\tau_E(y)>1-a\beta\,\}\).
As \(\tau_E\) is concave, hence continuous, on \(P\), the set \(Q\) is open and convex.
Moreover, as \(1-\tau_E\ge a\beta\) on \(P\setminus Q\), by~\eqref{eq:fibers-mean} we have
\[
a\beta\,|P\setminus Q|
\le
\int_{P\setminus Q}(1-\tau_E)\de y
\le
\int_P(1-\tau_E)\de y
\le
\frac{a\beta}{2}\,|P|,
\]
so that \(|Q|\ge|P|/2>0\), and \(Q\in\BK^{N-1}\).
By \cref{lem:rho-w,lem:large-subsets} in dimension \(N-1\), by~\eqref{eq:wP}, and by the definition of \(a\) in~\eqref{eq:def-a}, we have
\[
\rho(Q)
\ge
\frac{w^{(1)}(Q)}{2(N-1)}
\ge
\frac{w^{(1)}(P)}{4(N-1)^2}
\ge
\frac{4}{a\beta}.
\]
Let \(R\eqdef1/(a\beta)\), and let \(y_1\in Q\) be such that \(B_R(y_1)\subset Q\).
Over every \(y\in B_R(y_1)\), the fiber of \(E\) has length larger than \(1-a\beta\) and endpoints in \([0,1]\), so that it contains the interval \((a\beta,1-a\beta)\), which is nonempty by~\eqref{eq:beta0}.
Therefore,
\begin{equation}
\label{eq:cylinder}
\mathcal C
\eqdef
(a\beta,1-a\beta)\times B_R(y_1)
\subset
E
\subseteq
\Omega.
\end{equation}

\medskip
\textit{Step~4: A competitor for \(\lambda_{1,p}(\Omega)\).}
Let \(B_\rho(z_0)\subseteq\Omega\) be an inball of \(\Omega\), with center \(z_0=(x_0,y_0)\in X\times Y\), and let \(I\eqdef(x_0-\rho,x_0+\rho)\times\{y_0\}\) be its diameter parallel to \(X\).
For \(t\in(0,1)\), by convexity, the set
\begin{equation}
\label{eq:def-cylinder-in-O}
C_t\eqdef (1-t)I+t\mathcal C
\end{equation}
is contained in \(\Omega\), and we shall use it to estimate, via monotonicity, \(\lambda_{1,p}(\Omega)\).

To this aim, we notice that, being the Minkowski sum of a cylinder with a segment parallel to its axis, it is itself a cylinder.
In particular, its base is an \((N-1)\)-dimensional ball of radius \(tR\), whereas its height is
\[
\ell
\eqdef
2\rho(1-t)+t(1-2a\beta)
=
2\rho+t(1-2\rho)-2ta\beta.
\]
On the one hand, recalling that \(2\rho\le1\), see the discussion after~\eqref{eq:beta0}, and that \(t\in(0,1)\), we have \(\ell\le1\).
On the other hand, owing again to \(2\rho\le 1\), and by~\eqref{eq:rho-quarter},
\[
\ell
\ge
2\rho-2ta\beta
\ge
2\rho(1-4ta\beta).
\]
As \(t\in(0,1)\), \(4ta\beta\le\frac12\) by~\eqref{eq:beta0}, and since \((1-x)^{-1}\le1+2x\) for \(x\in[0,\frac12]\), we get
\begin{equation}
\label{eq:height}
\frac{2\rho}{\ell}
\le
1+8ta\beta.
\end{equation}
From now on, we fix \(t\eqdef\beta^{\frac{\bar p-1}{\bar p+1}}\in(0,1)\), so that, being \(R=(a\beta)^{-1}\),
\begin{equation}
\label{eq:choice-of-t}
t\beta
=
\beta^{\eta_p}
\qquad
\text{and}
\qquad
r
\eqdef
tR
=
\frac{\beta^{-\frac{2}{\bar p+1}}}{a}
\ge
1,
\end{equation}
where \(\eta_p\) has been defined in~\eqref{eq:eta}, and the inequality follows from~\eqref{eq:beta0}.
In particular, the set \(C_t\) in~\eqref{eq:def-cylinder-in-O} is, up to a translation, the cylinder \((0,\ell)\times B_r\), with \(r\) as above.

\medskip
\textit{Step~5: Proof of~\eqref{eq:HP-excess} when \(\beta\le a^{-3/2}\).}
Let \(\mu\eqdef\lambda_{1,p}(B_1)\), where \(B_1\subset\R^{N-1}\) is the unit ball, so that \(\lambda_{1,p}(B_r)=\mu\,r^{-p}\), and recall that \(\lambda_{1,p}\big((0,\ell)\big)=(\pi_p/\ell)^p\).
By Step~4, by the monotonicity of the eigenvalue, and by \cref{lem:products}, as \(\ell\le1\le r\), we have
\begin{equation}
\label{eq:lambda-cyl}
\lambda_{1,p}(\Omega)
\le
\lambda_{1,p}\big((0,\ell)\times B_r\big)
\le
\Big(\frac{\pi_p}{\ell}\Big)^p\big(1+b_{N,p}\,r^{-\bar p}\big),
\end{equation}
where
\[
b_{N,p}
\eqdef
\begin{cases}
\mu\,\pi_p^{-p}
&
\text{if }p\le2,
\\[2pt]
C_p\big(\mu^{\sfrac2p}\pi_p^{-2}+\mu\,\pi_p^{-p}\big)
&
\text{if }p>2,
\end{cases}
\]
with \(C_p\) as in \cref{lem:products}.
Indeed, if \(p\le2\), then~\eqref{eq:lambda-cyl} follows from~\eqref{eq:products-le2} and \(\ell^p\le1\).
If instead \(p>2\), then it follows from~\eqref{eq:products-ge2}, paired with \(\ell\le 1\le r\), as
\[
\Big(\frac{\pi_p}{\ell}\Big)^{p-2}\big(\mu\,r^{-p}\big)^{\frac2p}
\le
\Big(\frac{\pi_p}{\ell}\Big)^p\frac{\mu^{\sfrac2p}}{\pi_p^2}\,r^{-2}
\qquad
\text{and}
\qquad
\mu\,r^{-p}
\le
\Big(\frac{\pi_p}{\ell}\Big)^p\frac{\mu}{\pi_p^p}\,r^{-2}.
\]
Taking the \(p\)-th root in~\eqref{eq:lambda-cyl}, recalling the definition of \(\alpha\) in~\eqref{eq:defs-alpha-beta}, and using \((1+x)^{\sfrac1p}\le1+x\) for \(x\ge0\), the identity \(r^{-\bar p}=a^{\bar p}\beta^{\eta_p}\), which follows from~\eqref{eq:choice-of-t}, and~\eqref{eq:height} with \(t\beta=\beta^{\eta_p}\), we get
\[
1+\alpha
\le
\frac{2\rho}{\ell}\big(1+b_{N,p}\,a^{\bar p}\beta^{\eta_p}\big)
\le
\big(1+8a\beta^{\eta_p}\big)\big(1+b_{N,p}\,a^{\bar p}\beta^{\eta_p}\big)
\le
1+M\beta^{\eta_p},
\]
where \(M\eqdef8a+b_{N,p}\,a^{\bar p}(1+8a)\), and we used \(\beta^{2\eta_p}\le\beta^{\eta_p}\), as \(\beta\le1\).
This is the upper bound in~\eqref{eq:HP-excess} when \(\beta\le a^{-3/2}\), with \(M\) in place of \(m_{N,p}\).

\medskip
\textit{Step~6: Proof of~\eqref{eq:HP-excess} when \(\beta>a^{-3/2}\).}
As \(\alpha<\beta\), \(0<\eta_p-1\le\frac13\), and \(\beta>a^{-3/2}\), we have
\[
\alpha
<
\beta
=
\beta^{1-\eta_p}\beta^{\eta_p}
<
a^{\frac32(\eta_p-1)}\beta^{\eta_p}
\le
a^{\frac12}\beta^{\eta_p}
\le
M\beta^{\eta_p},
\]
where in the last inequality we used \(M\ge8a\ge a^{1/2}\).
Together with Step~5, this shows that~\eqref{eq:HP-excess} holds for every \(\Omega\in\BK^N\), with \(m_{N,p}\eqdef M\).

\medskip
\textit{Step~7: Proofs of~\eqref{eq:HP-intro} and of~\eqref{eq:expansion}.}
Recalling the definitions of \(\alpha,\beta\) in~\eqref{eq:defs-alpha-beta}, by~\eqref{eq:rewriting-F-Lambda}, resp., by~\eqref{eq:deficits}, and~\eqref{eq:h-rho},
\[
\delta_{\infty,p}[\Omega]=\frac{\alpha}{1+\alpha}\le\alpha,
\qquad
\text{resp., }
\beta=(1+\beta)\,\delta_{\infty,1}[\Omega]\le N\,\delta_{\infty,1}[\Omega],
\]
so that inequality~\eqref{eq:HP-excess} gives~\eqref{eq:HP-intro} with \(C_{N,p}'\eqdef N^{4/3}m_{N,p}\).
Moreover, by~\eqref{eq:deficits-product}, with \(\infty\), \(p\), and \(1\) in place of \(p\), \(r\), and \(q\), respectively, we have \(1-\delta_{\infty,1}=(1-\delta_{\infty,p})(1-\delta_{p,1})\), so that, as both \(\delta_{\infty,p}\) and \(\delta_{p,1}\) are nonnegative by~\eqref{eq:deficits}, inequality~\eqref{eq:HP-intro} gives
\[
\delta_{\infty,1}[\Omega]-\delta_{p,1}[\Omega]
=
\delta_{\infty,p}[\Omega]\,\big(1-\delta_{p,1}[\Omega]\big)
\le
\delta_{\infty,p}[\Omega]
\le
C'_{N,p}\,\delta_{\infty,1}[\Omega]^{\eta_p},
\]
that is,~\eqref{eq:expansion}.
\end{proof}

\begin{remark}[Improved rate for ratios]
\label{rem:ratios-improved}
For \(1<q<p\le+\infty\), the exponent \(1/2\) in~\eqref{eq:B-upper} can be improved by means of \cref{prop:reverse-HP}.
Indeed, by~\eqref{eq:rewriting-F-Lambda}, as~\eqref{eq:hersch-p} reads as \(\Lambda_p\ge\Lambda_\infty\), we have \(\delta_{p,q}\le\delta_{\infty,q}\), so that~\eqref{eq:HP-intro} with \(q\) in place of \(p\), together with~\eqref{eq:deficits} and~\eqref{eq:suff}, gives, for every \(\Omega\in\BK^N\),
\[
\delta_{p,q}[\Omega]
\le
\delta_{\infty,q}[\Omega]
\le
C'_{N,q}\,\delta_{\infty,1}[\Omega]^{\eta_q}
\le
C'_{N,q}\,c_N^{\eta_q}\,\wrel(\Omega)^{\frac{\eta_q}{2}},
\]
and \(\frac{\eta_q}{2}=\frac{\min\{q,2\}}{\min\{q,2\}+1}>\frac12\).
\end{remark}

We now deduce the comparability of the deficits for \(q=1\).
For small values of \(\delta_{\infty,1}\), it follows from~\eqref{eq:expansion}, which says that \(\delta_{p,1}\) and \(\delta_{\infty,1}\) coincide up to higher order terms, whereas for large values of \(\delta_{\infty,1}\) we rely on \cref{thm:qrc}.

\begin{theorem}[Reverse estimate]
\label{thm:reverse-estimate}
Let \(N\ge2\) and \(p\in(1,+\infty)\).
There exists a constant \(C_{N,p}>0\) such that, for every \(\Omega\in\BK^N\), one has
\begin{equation}
\label{eq:reverse-estimate}
\delta_{p,1}[\Omega]
\le
\delta_{\infty,1}[\Omega]
\le
C_{N,p}\,\delta_{p,1}[\Omega].
\end{equation}
\end{theorem}

\begin{proof}[Proof of \cref{thm:reverse-estimate}]
Let \(\Omega\in\BK^N\), and let \(\beta\) be as in~\eqref{eq:defs-alpha-beta}.
As \(\Omega\) is fixed, we drop it from the notation of the deficits.
The first inequality in~\eqref{eq:reverse-estimate} is~\eqref{eq:deficits}.

As for the second one, let \(\delta_\ast\eqdef\big(2C'_{N,p}\big)^{-1/(\eta_p-1)}\), where \(\eta_p\) has been defined in~\eqref{eq:eta}, that is, \(C'_{N,p}\,\delta_\ast^{\eta_p-1}=\frac12\).
If \(\delta_{\infty,1}\le\delta_\ast\), then, as \(\eta_p>1\), we have
\[
C'_{N,p}\,\delta_{\infty,1}^{\eta_p-1}\le C'_{N,p}\,\delta_\ast^{\eta_p-1}=\frac12,
\]
so that~\eqref{eq:expansion} gives
\[
\delta_{p,1}
\ge
\delta_{\infty,1}-C'_{N,p}\,\delta_{\infty,1}^{\eta_p-1}\,\delta_{\infty,1}
\ge
\frac12\,\delta_{\infty,1}.
\]
If instead \(\delta_{\infty,1}>\delta_\ast\), then, as \(\delta_{\infty,1}\le\beta\) by~\eqref{eq:deficits}, by \cref{thm:qrc} and by~\eqref{eq:suff}, which reads as \(\beta\le c_N\sqrt{\wrel(\Omega)}\), we have
\[
\delta_{p,1}
\ge
g_{N,p}\,\wrel(\Omega)
\ge
\frac{g_{N,p}}{c_N^2}\,\beta^2
\ge
\frac{g_{N,p}}{c_N^2}\,\delta_{\infty,1}^2
\ge
\frac{g_{N,p}\,\delta_\ast}{c_N^2}\,\delta_{\infty,1}.
\]
Therefore, the second inequality in~\eqref{eq:reverse-estimate} holds with the choice
\[
C_{N,p}\eqdef\max\big\{2,\,c_N^2/(g_{N,p}\,\delta_\ast)\big\}.
\qedhere
\]
\end{proof}

Finally, we compare the geometric deficit with the cylinder defect \(\varepsilon(\Omega)\) defined in~\eqref{eq:eps-def}.
In words, \(\rho h\) is close to \(1\) if and only if \(\Omega\), at unit minimal width, contains a cylinder of height close to \(1\) over a ball of large radius.
The lower bound below follows from Steps~1--3 in the proof of \cref{prop:reverse-HP}, which provide such a cylinder inside the Cheeger set of \(\Omega\), and the upper bound from \cref{lem:cyl-competitor}.

\begin{proposition}[The cylinder defect]
\label{prop:cylinder-defect}
Let \(N\ge2\).
There exists a constant \(\kappa_N'>0\) such that, for every \(\Omega\in\BK^N\), one has
\begin{equation}
\label{eq:cyl-defect}
\kappa_N'\,\varepsilon(\Omega)
\le
\rho(\Omega)\,h(\Omega)-1
\le
2N\,\varepsilon(\Omega).
\end{equation}
\end{proposition}

\begin{remark}
\label{rem:kappa_N}
For the sake of completeness, we remark that the constant \(\kappa_N'\) in the statement of \cref{prop:cylinder-defect} can be chosen as
\[
\kappa_N'
=
\Big(\frac{\gamma_N}{64(N-1)^2}\Big)^{\frac32}
=
\Big(\frac{3\pi}{2^{N+9}\sqrt2\,N^3(N-1)^2(N-2)^{N-2}}\Big)^{\frac32},
\]
with \(\gamma_N\) as in~\eqref{eq:rho-h-lower}, and with the convention \(0^0=1\).
Accordingly, the constants in~\eqref{eq:eps-intro} can be chosen as \(\kappa_N=\kappa_N'/N\) and \(K_N=2N\).
\end{remark}
\begin{proof}
All the quantities involved are invariant under rigid motions and dilations, so that we may assume \(w^{(1)}(\Omega)=1\), we let \(\beta\) be as in~\eqref{eq:defs-alpha-beta}, and we set \(\varepsilon\eqdef\varepsilon(\Omega)\), see~\eqref{eq:eps-def}.

As for the lower bound, we note that Steps~1--3 in the proof of \cref{prop:reverse-HP} do not involve \(p\), and neither does the threshold \(a^{-3/2}\).
Hence, they show that, if \(\beta\le a^{-3/2}\), then \(\Omega\) contains the cylinder~\eqref{eq:cylinder}, of height \(1-2a\beta\) over a ball of radius \(1/(a\beta)\).
In this case, we let \(t\eqdef2a\beta\), which is at most \(\frac14\) by~\eqref{eq:beta0}.
As the radius of the cylinder is \(1/(a\beta)=2/t\), we have \(R_\Omega(t)\ge2/t\ge1/t\), so that \(\varepsilon\le t=2a\beta\) by~\eqref{eq:eps-def}.
If instead \(\beta>a^{-3/2}\), then \(\varepsilon\le1<a^{3/2}\beta\).
Hence, in both cases \(\varepsilon\le a^{3/2}\beta\), since \(2a\le a^{3/2}\) as \(a\ge64\), see the discussion after~\eqref{eq:def-a}, and the lower bound in~\eqref{eq:cyl-defect} holds with \(\kappa_N'\eqdef a^{-3/2}\).

As for the upper bound, if \(\varepsilon\ge\frac12\), then \(\beta\le N-1\le2(N-1)\,\varepsilon\) by~\eqref{eq:h-rho}.
Assume then \(\varepsilon<\frac12\).
For every \(t\in(0,\frac12]\) with \(R_\Omega(t)\ge1/t\), \cref{lem:cyl-competitor} gives
\[
\beta
\le
2t+\frac{N-1}{2}\,t
=
\frac{N+3}{2}\,t.
\]
By the definition~\eqref{eq:eps-def} of \(\varepsilon\), and as \(\varepsilon<\frac12\), the infimum of such \(t\) is \(\varepsilon\), so that \(\beta\le\frac{N+3}{2}\,\varepsilon\).
As \(\frac{N+3}{2}\le2N\) and \(2(N-1)\le2N\), in both cases we have \(\beta\le2N\varepsilon\), which is the upper bound in~\eqref{eq:cyl-defect}.
\end{proof}

%%%%%%%%%%%%%%%%%%%%%%%%%
%%%%%%%%%%%%%%%%%%%%%%%%%
%%%%%%%%%%%%%%%%%%%%%%%%%
%%%%%%%%%%%%%%%%%%%%%%%%%

\section{Proofs of the main results}
\label{sec:cons}

\begin{proof}[Proof of \cref{thm:A}]
By \cref{thm:sufficiency}, condition~\ref{item:A-wrel} implies~\ref{item:A-every}.
Trivially,~\ref{item:A-every} implies~\ref{item:A-some}.
Finally, assume~\ref{item:A-some} for some \(1\le q<p\le+\infty\).
If \(q=1\) and \(p<\infty\), then~\ref{item:A-wrel} follows from \cref{thm:qrc}.
If \(q=1\) and \(p=\infty\), then \(F_{\infty,1}=1/(\rho h)\), and~\ref{item:A-wrel} follows from \cref{prop:rho-h-lower}.
If \(q>1\), then~\ref{item:A-wrel} follows from \cref{thm:ratios}.
Finally, as \(\wrel\) is invariant under dilations, the equivalence between~\ref{item:A-wrel} and~\ref{item:A-slab} is \cref{prop:slab} applied to \(\Omega_n/w^{(1)}(\Omega_n)\).
\end{proof}

\begin{remark}[The planar case]
\label{rem:planar}
For \(N=2\), \cref{thm:A} can be rephrased in terms of the diameter.
Indeed, let \((\Omega_n)_n\subset\BK^2\) have constant minimal width \(w_0>0\).
By \cref{lem:widths}\ref{item:widths-box}, and since \(w^{(2)}(\Omega_n)\le\diam(\Omega_n)\), we have
\[
w^{(2)}(\Omega_n)
\le
\diam(\Omega_n)
\le
\Big(w_0^2+w^{(2)}(\Omega_n)^2\Big)^{\sfrac12},
\]
so that \(\diam(\Omega_n)\to+\infty\) if and only if \(\wrel(\Omega_n)=w_0/w^{(2)}(\Omega_n)\to0\).
Hence, for \((p,q)=(2,1)\), \cref{thm:A} recovers the result of Parini~\cite[Prop.~4.1]{Par17}, see also~\cite[Prop.~3.11]{CLS26}, namely that such a sequence is maximizing if and only if its diameter diverges.
For \(1<q<p<+\infty\), the analogous characterization, at fixed area, was proved in~\cite[Cor.~6.4]{DP26}.
\end{remark}

\begin{proof}[Proof of \cref{thm:B}]
By~\eqref{eq:deficits} and \cref{thm:sufficiency}, for every \(\Omega\in\BK^N\) and for every \(1\le q<p\le+\infty\) we have
\[
\delta_{p,q}[\Omega]
\le
\delta_{\infty,1}[\Omega]
\le
\rho(\Omega)\,h(\Omega)-1
\le
c_N\sqrt{\wrel(\Omega)},
\]
which gives~\eqref{eq:B-upper}.
As for~\eqref{eq:B-lower}, for \(p<\infty\) it is~\eqref{eq:qrc-p}.
For \(p=\infty\), by \cref{prop:rho-h-lower}, and since \(\rho h\le N\) by~\eqref{eq:h-rho}, we have
\[
\delta_{\infty,1}[\Omega]
=
\frac{\rho(\Omega)h(\Omega)-1}{\rho(\Omega)h(\Omega)}
\ge
\frac{\gamma_N}{N}\,\wrel(\Omega),
\]
so that~\eqref{eq:B-lower} holds with \(g_{N,\infty}\eqdef\gamma_N/N\).
Finally, let \(q=1\).
Owing to the chain~\eqref{eq:chain-intro}, the optimality of each exponent needs to be checked only at one of its ends.
The exponent \(1/2\) is optimal by \cref{prop:sharp}, which bounds \(\delta_{p,1}\), and hence \(\delta_{\infty,1}\), from below by a multiple of \(\sqrt{\wrel}\) along the sets \(\Omega_\omega\), whereas the exponent \(1\) is optimal by \cref{rem:order}, which bounds \(\delta_{\infty,1}\), and hence \(\delta_{p,1}\), from above by a multiple of \(\wrel\) along the boxes \(\Sigma_\ell\).
\end{proof}

\begin{remark}[Monotonicity of the deficits]
\label{rem:p-DP}
By~\cite[Thm.~1.1 and Rem.~6.2]{DP26}, the deficit \(\delta_{p,q}\) is nondecreasing in \(p\) and nonincreasing in \(q\).
In particular, for \(p\ge2\), the bound~\eqref{eq:B-lower} also follows from the case \(p=2\), as \(\delta_{p,1}\ge\delta_{2,1}\ge g_{N,2}\,\wrel\), while for \(1<p<2\) this argument breaks down.
Similarly, a lower bound on \(\delta_{p,q}\) with \(q>1\) cannot be deduced from~\eqref{eq:B-lower} in this way, as \(\delta_{p,q}\le\delta_{p,1}\).
By the same monotonicity, the constants \(g_{N,p}\) in~\eqref{eq:B-lower} can be taken nondecreasing in \(p\), and the constants \(C_{N,p}\) in~\eqref{eq:reverse-intro} nonincreasing in \(p\).
On the contrary, they necessarily degenerate as \(p\to1\): for a fixed \(\Omega\in\BK^N\), one has \(\lambda_{1,p}(\Omega)^{1/p}\to h(\Omega)\) and \(\pi_p\to2\), so that \(\delta_{p,1}[\Omega]\to0\), whereas \(\delta_{\infty,1}[\Omega]>0\), and thus \(g_{N,p}\to0\) and \(C_{N,p}\to+\infty\).
\end{remark}

\begin{remark}[Lower bounds for \(q>1\)]
\label{rem:q-lower}
For \(1<q<p\le+\infty\), \cref{thm:ratios} gives no rate, and we do not know whether \(\delta_{p,q}\) is bounded from below by a power of \(\wrel\).
Such a bound does not follow from~\eqref{eq:B-lower}, see \cref{rem:p-DP}, and it would require a quantitative version of the strict monotonicity in~\cite[Thm.~1.1]{DP26}.
Its exponent would be at least \(\eta_q>1\), as \(\delta_{p,q}\le m_{N,q}\big(2N\,\varepsilon\big)^{\eta_q}\) by~\eqref{eq:hersch-p},~\eqref{eq:HP-excess} with exponent \(q\), and \cref{prop:cylinder-defect}, while \(\varepsilon\) is of order \(\wrel\) for boxes.
\end{remark}

\begin{proof}[Proof of \cref{thm:C}]
Inequality~\eqref{eq:reverse-intro} is~\eqref{eq:reverse-estimate}.
Let \(\beta\) be as in~\eqref{eq:defs-alpha-beta}, so that \(\delta_{\infty,1}=\beta/(1+\beta)\) by~\eqref{eq:deficits}.
As \(0\le\beta\le N-1\) by~\eqref{eq:h-rho}, we have
\[
\frac{\beta}{N}
\le
\delta_{\infty,1}
\le
\beta,
\]
so that~\eqref{eq:eps-intro} follows from \cref{prop:cylinder-defect}, with \(\kappa_N\eqdef\kappa_N'/N\) and \(K_N\eqdef2N\).

Finally, let \(\wrel(\Omega_n)\to0\), so that \(\delta_{\infty,1}[\Omega_n]\to0\) by~\eqref{eq:B-upper}.
Dividing~\eqref{eq:expansion} by \(\delta_{\infty,1}[\Omega_n]>0\), and by~\eqref{eq:deficits}, we get
\[
1-C'_{N,p}\,\delta_{\infty,1}[\Omega_n]^{\eta_p-1}
\le
\frac{\delta_{p,1}[\Omega_n]}{\delta_{\infty,1}[\Omega_n]}
\le
1,
\]
and the claim on their matching asymptotics follows, as \(\eta_p>1\).
\end{proof}

%%% BIBLIO %%%
\bibliographystyle{plainurl}
\bibliography{biblio}

\end{document}